\documentclass[11pt]{article}
\usepackage{amsmath,amssymb,amsthm,mathtools}
\usepackage[margin=1.05in,a4paper]{geometry}
\usepackage{graphicx,xcolor}
\usepackage{tikz,tikz-cd}
\usetikzlibrary{arrows.meta,positioning,calc}
\usepackage[colorlinks=true,linkcolor=blue,citecolor=blue,urlcolor=blue]{hyperref}
\hypersetup{pdftitle={Hernandez's conjecture on periodic folding of q-characters},
 pdfauthor={Xiaomin Tang and Yu Zhang}}
\tikzset{>=Stealth}
\newtheorem{theorem}{Theorem}[section]
\newtheorem{proposition}[theorem]{Proposition}
\newtheorem{lemma}[theorem]{Lemma}
\newtheorem{corollary}[theorem]{Corollary}
\theoremstyle{definition}
\newtheorem{definition}[theorem]{Definition}
\theoremstyle{remark}
\newtheorem{remark}[theorem]{Remark}
\allowdisplaybreaks[2]
\newcommand{\InlineFigure}[1]{\resizebox{\linewidth}{!}{#1}}
\title{Hernandez's conjecture on periodic folding of $q$-characters}
\author{Xiaomin Tang and Yu Zhang}
\date{}
\newcommand{\C}{\mathbb C}
\newcommand{\Q}{\mathbb Q}
\newcommand{\Z}{\mathbb Z}
\newcommand{\N}{\mathbb N}
\newcommand{\PP}{\mathbb P}
\newcommand{\IC}{\operatorname{IC}}
\newcommand{\Hom}{\operatorname{Hom}}
\newcommand{\End}{\operatorname{End}}
\newcommand{\GL}{\operatorname{GL}}
\newcommand{\wt}{\operatorname{wt}}
\newcommand{\ch}{\chi_q}
\newcommand{\red}{\mathrm{red}}
\newcommand{\reg}{\mathrm{reg}}
\newcommand{\M}{\mathfrak M}
\newcommand{\Vt}{\widetilde V}
\newcommand{\Wt}{\widetilde W}
\newcommand{\Qt}{\widetilde Q}
\newcommand{\Xt}{\widetilde X}
\newcommand{\cH}{\mathsf H}
\newcommand{\cP}{\mathcal P}
\newcommand{\cI}{\mathcal I}
\newcommand{\pH}{{}^{p}\!H}
\newcommand{\Aroot}{\mathsf A}
\newcommand{\topm}{\mathsf M}
\newcommand{\sm}{\mathsf m}
\newcommand{\ph}{\Phi_p}
\newcommand{\supp}{\operatorname{supp}}
\newcommand{\Oint}{\mathcal O_{\mathrm{int}}}
\newcommand{\Uinf}{\mathcal U_q(L\mathfrak{sl}_\infty)}
\newcommand{\Up}{\mathcal U_q(\mathfrak{sl}_{p,\mathrm{tor}})}
\newcommand{\Db}{D^b_c}

\begin{document}
\maketitle
\begin{center}
\small School of Mathematics and Statistics, Heilongjiang University, Harbin 150080, China\\[2pt]
\texttt{tangxm@hlju.edu.cn} (corresponding author); \texttt{zhangyu@hlju.edu.cn}
\end{center}
\begin{abstract}
We prove Hernandez's positivity conjecture for the periodic folding of
$q$-characters of simple integrable highest $\ell$-weight modules over
the quantum loop algebra of the infinite Dynkin line. For every period
$p\ge2$ and every $q\in\mathbb C^*$ not a root of unity, the folded
$q$-character is a finite nonnegative integral combination of simple
quantum toroidal $q$-characters. The simple module with the folded
highest monomial occurs exactly once. Our proof uses a deck-torus
action on graded quiver varieties. We identify the reduced affine
fixed locus with a single finite source variety, although the finite
source Levi needed to calculate an individual coefficient may vary.
Over that common base, hyperbolic restriction sends a target standard
complex to a direct sum of shifted source standard complexes. Purity
gives an actual splitting, and the origin intersection-complex
multiplicities yield the nonnegative character coefficients. The
argument includes the two-edge case $p=2$ with Hernandez's modified
Cartan matrix and retains full ordinary weights.
\end{abstract}
\par\medskip
\section{Introduction}

The Drinfeld presentations of the quantum loop algebra of the infinite
Dynkin line and of quantum toroidal algebras of type $A$ suggest a periodic
relation between their representations; see \cite{Her09} for background on quantum affinizations. At the level of $q$-characters there is a direct map:
it sends the variable $Y_{i,a}$ to $Y_{\bar i,a}$ and leaves the spectral
parameter $a$ unchanged. The representation-theoretic question is whether
the resulting formal expression is the character of a module.
Our main theorem gives an affirmative answer: for every simple integrable
highest $\ell$-weight module $L$ on the infinite line and every period
$p\ge2$,
\[
 \Phi_p(\chi_q(L))=\sum_{\nu}h_{\nu}\chi_q(L_{p,\nu}),
 \qquad h_{\nu}\in\mathbb Z_{\ge0},
\]
where the sum is finite and the $L_{p,\nu}$ are simple integrable
quantum toroidal modules. The summand with highest monomial obtained
by folding that of $L$ has coefficient one. Theorem~\ref{thm:main}
specifies the complete monomials and Theorem~\ref{thm:geometric}
identifies the multiplicities geometrically.

For simple objects in the integrable category $\Oint$ of $\Uinf$,
Hernandez proved that the folded expression is a virtual quantum toroidal
character and conjectured that it is an actual character
\cite[Section~5, Conjecture 5.3]{Her11}. Although folding preserves the
nonnegative coefficients of the Laurent expansion, actualness requires
nonnegative coefficients in the basis of simple characters. These are
different assertions: a virtual combination of simple characters can
have nonnegative Laurent coefficients. Equivalently, writing
$\mathcal C_p^+$ for the additive monoid of finite nonnegative integral
combinations of target simple characters, the problem is to prove
\[
 \Phi_p\bigl(\chi_q(L)\bigr)\in\mathcal C_p^+,
\]
not just positivity of the individual monomial coefficients. The
folding identifies vertices along the covering
$\mathbb Z\to\mathbb Z/p\mathbb Z$, so different source monomials can
contribute to the same target monomial. The issue is whether these
contributions assemble into entire simple characters of the periodic
diagram. There is no reason a priori for the folded module to remain
simple.

Hernandez proved the conjecture for Kirillov--Reshetikhin modules
\cite[Theorem 4.2]{Her11}. Related actualness results for particular extremal
fundamental loop-weight modules were established by Mansuy
\cite[Theorem 5.3]{Man15}. In his notation $n=p-1\ge2$, the family
$V(Y_{\ell,a}Y_{0,aq^\ell}^{-1})$ is covered when $n$ is even and
$\ell\le n+1$, or when $n$ is odd and $\ell\le(n+1)/2$.
These extremal modules have a different scope from the arbitrary highest
$\ell$-weight simple modules considered here. More recently, Silberberg
obtained actualness for further restricted families through cluster-algebra
folding \cite{Sil26}. Negu\c{t}--Wang prove a covering formula for simple
$q$-characters under spectral-separation hypotheses
\cite[Theorem 4.10]{NW26}. In their spectral-preserving specialization
$\omega_i=1$, the hypotheses exclude coincident lifts such as
$Y_{0,a}Y_{p,a}$, which are allowed here. For the
target algebras, Laurie develops tensor products, $q$-characters, and
$R$-matrices \cite{Lau26}; the periodic-folding question requires an
additional comparison with the infinite-line source.

The geometric character formula of Nakajima \cite[Section~3]{Nak11} expresses
simple-character coefficients as multiplicities of intersection complexes
in proper direct images from graded quiver varieties. The
cluster-algebra approach of Hernandez--Leclerc \cite{HL16} gives
geometric character formulas for tensor products of Kirillov--Reshetikhin
modules. The present problem concerns the simple-character basis
without restricting to such products. To use that formula
for periodic folding, one must compare the geometry of a line covering
with the geometry of the cycle. We put a deck-torus action on the target
varieties and identify its fixed varieties with the covering varieties.
Hyperbolic restriction then provides the desired positive comparison of
intersection-complex multiplicities.

The geometric content specific to periodic folding is the comparison in
Theorem~\ref{thm:geometric}. Although the finite source Levi grows with
the coefficient being computed, the reduced affine fixed locus is one
finite source variety independent of that coefficient. Over this base,
the deck action gives an actual direct-sum formula for restricted
standard complexes. Its source-origin intersection-complex
multiplicities yield the positive simple-character expansion of
Theorem~\ref{thm:main}. The common base permits a single family of
multiplicities to control the entire infinite-source character; the
derived splitting gives positivity that an Euler identity alone would
not supply.

The localization and splitting methods used here have established
antecedents. Fixed-point descriptions by covering quivers and attracting
bundle constructions are part of the localization theory developed, for
example, in Mozgovoy \cite{Moz23}. The closed-filtration splitting argument
goes back to Lusztig \cite[Section~8.1.6]{Lus93}; a vector-bundle version is
restated by Fang--Lan--Xiao \cite[Lemma 3.12]{FLX25}. Nakajima's
restriction constructions already combine decompositions of standard
complexes with positivity for intersection complexes
\cite[Section~3.5]{Nak11} and \cite[Lemma 3.11 and Section~4(iv)]{Nak13}.
Here the torus acts on arrows as well as on the framing. The deck
degrees have total $1$ around the cycle, whereas vertex-potential
differences have total $0$. Thus this action cannot be reduced to a
framing-only action by vertex scalars. The additional work is to identify
its reduced affine fixed base and to prove the relative splitting with
its possibly nonzero cohomological shifts.

\subsection{Algebras, complete monomials, and folding}

Quantum affinization introduces a loop parameter into the Drinfeld
presentation of a quantum group. The quantum loop algebra used here is
its central quotient; for an affine type $A$ diagram, the same
construction gives the quantum toroidal algebra. The diagram vertex
and the spectral parameter are separate labels. Periodic folding
changes the former and preserves the latter.

Fix $q\in\C^*$ that is not a root of unity and an integer $p\ge2$.
The source is Hernandez's algebra $\Uinf$, namely the quotient of its
quantum affinization on which the vertical central element
$c^{\pm1/2}$ acts as $1$. The target is the corresponding central quotient
of $\Up$. Our period $p$ is $n+1$ in \cite{Her11}; thus $\ph$ below is
Hernandez's $\phi_n$.

Let $\Qt$ be the unoriented line with vertex set $\Z$, and let $Q_p$ be
its period-$p$ quotient, with covering map
$\rho:\Z\to\Z/p\Z$. For $p\ge3$, $Q_p$ is the cycle. For $p=2$, it
has two vertices and \emph{two distinct parallel unoriented edges}.
Each unoriented edge is doubled, and all arrow labels are retained.
At this endpoint we use precisely the quantum Cartan matrix
\begin{equation}\label{eq:p2}
 C_q=\begin{pmatrix}q+q^{-1}&-2\\-2&q+q^{-1}\end{pmatrix}
\end{equation}
of Hernandez \cite[Remark 4.1]{Her11} and Nakajima
\cite[Remark 3.13]{Nak11}. More explicitly, let $C(z)$ denote this
matrix with $q$ replaced by $z$, and put
$[m]_q=(q^m-q^{-m})/(q-q^{-1})$. In the central quotient, Hernandez's
Cartan--root mode relation \cite[Section~4]{Her11} is
\[
 [h_{i,m},x_{j,r}^{\pm}]
 =\pm\frac{[m]_q}{m}C_{ij}(q^m)x_{j,r+m}^{\pm}
 \qquad(m\ne0).
\]
Its off-diagonal coefficient is $\mp2[m]_q/m$, as required by the
two parallel edges. The alternative coefficient $\mp[2m]_q/m$,
corresponding to off-diagonal entry $-(q+q^{-1})$, is not used.
Indeed, the two neighbors $i-1$ and $i+1$ on the line become the
same vertex modulo $2$, but their arrows remain distinct. Thus,
on finite root vectors, the pushed-down adjacency operator has
matrix $\begin{psmallmatrix}0&2\\2&0\end{psmallmatrix}$.
This yields \eqref{eq:p2} by keeping the two identical spectral
shifts, rather than by replacing the classical off-diagonal entry
$-2$ with $-[2]_q$. In particular,
\[
 \det C_q=(q+q^{-1})^2-4=(q-q^{-1})^2\ne0,
 \qquad
 \det\begin{pmatrix}[2]_q&-[2]_q\\
                   -[2]_q&[2]_q\end{pmatrix}=0 .
\]
The target at $p=2$ is the quantum toroidal algebra in the convention
in \cite[Remark 4.1]{Her11} and \cite[Remark 3.13]{Nak11};
no identification with a different rank-two presentation is
required or claimed.

The modules considered here decompose into joint generalized eigenspaces
of the commuting Drinfeld Cartan currents, called $\ell$-weight spaces. An $\ell$-weight
is encoded by rational functions; the variables $Y_{i,a}$ record their
elementary factors. The original $q$-character construction is due to Frenkel--Reshetikhin \cite{FR99}.

\begin{definition}
For an $\ell$-weight module $M$ in the categories considered here,
its $q$-character is
\[
 \chi_q(M)=\sum_{\boldsymbol\psi}
       \dim_{\mathbb C} M_{\boldsymbol\psi}\,m(\boldsymbol\psi),
\]
where $M_{\boldsymbol\psi}$ is the joint generalized $\ell$-weight
space and $m(\boldsymbol\psi)$ is its monomial label. The sum is
understood in the highest-root-cone completion.
\end{definition}
The ordinary weight is retained as an additional grading below.

The category $\Oint$ consists of the integrable source modules whose
restriction to the horizontal quantum group has finite-dimensional weight
spaces and weights in a finite union of downward root cones.
Integrability means local nilpotence of the simple raising and lowering
operators. Hernandez's classification
\cite[Theorem 3.8]{Her11} states that \emph{every} simple object of this
category is a highest $\ell$-weight module determined by a finite family
of Drinfeld polynomials. Its highest $Y$-monomial is therefore
\begin{equation}\label{eq:source-top}
 m_Y=\prod_{i\in\Z,\ a\in\C^*}Y_{i,a}^{\widetilde w_i(a)},
 \qquad \widetilde w_i(a)\in\N,\qquad
 \#\supp\widetilde w<\infty.
\end{equation}
Choose a compatible ordinary highest weight $\widetilde\lambda$,
and write $\sm=(\widetilde\lambda,m_Y)$ and the corresponding simple
module as $L_\infty(\sm)$.
There is no restriction on the height, spectral width, parity, or
factorization of \eqref{eq:source-top}. Its spectral parameters may occupy
any finite collection of $q^\Z$-cosets.

We retain complete ordinary weights in addition to the $Y$ variables.
Equivalently, we use the Cartan extension for the full root datum, or keep
the compatible full-weight grading on the representation of the
central quotient; see \cite[Section~1.3]{Nak01}.
\begin{definition}
A complete monomial is a pair $(\mu,m_Y)$ with
$m_Y=\prod_{i,a}Y_{i,a}^{u_i(a)}$ such that
\[
 u_i(a)\in\mathbb Z,\qquad \#\supp u<\infty,\qquad
 \langle h_i,\mu\rangle=\sum_a u_i(a).
\]
It is dominant if $u_i(a)\ge0$ for every $(i,a)$.
\end{definition} Fix one compatible weight $\lambda$ for the folded
highest $Y$-monomial and put
\begin{equation}\label{eq:target-top}
 \topm=\left(\lambda,\prod_{\bar i,a}Y_{\bar i,a}^{w_{\bar i}(a)}\right),
 \qquad
 w_{\bar i}(a)=\sum_{i\equiv\bar i\ (p)}\widetilde w_i(a).
\end{equation}
We record the $q$-character in these complete monomials, so that the
ordinary weight remains part of each term.

For a doubled arrow $h$, denote its origin by $o(h)$ and its terminus
by $t(h)$. On either graph the complete root monomial is
\begin{equation}\label{eq:root}
 \Aroot_{i,a}=
 \left(\alpha_i,
 Y_{i,aq^{-1}}Y_{i,aq}
 \prod_{h:\,o(h)=i}Y_{t(h),a}^{-1}\right).
\end{equation}
In particular, at $p=2$ the $Y$-part of the root monomial folds as
\[
 \Phi_2\left(Y_{i,aq^{-1}}Y_{i,aq}
       Y_{i-1,a}^{-1}Y_{i+1,a}^{-1}\right)
 =Y_{\bar i,aq^{-1}}Y_{\bar i,aq}Y_{\overline{i+1},a}^{-2}.
\]
This is precisely the root monomial for the two-edge convention.
A root dimension vector
$v=(v_i(a))$ always has finite support and nonnegative integer entries,
unless explicitly stated otherwise, and
$\Aroot^{-v}=\prod_{i,a}\Aroot_{i,a}^{-v_i(a)}$.
The folding on the highest root cone is
\begin{equation}\label{eq:fold}
 \ph\bigl(\sm\Aroot^{-\widetilde v}\bigr)
 =\topm\Aroot^{-\rho\widetilde v},
 \qquad
 (\rho\widetilde v)_{\bar i}(a)
 =\sum_{i\equiv\bar i\ (p)}\widetilde v_i(a).
\end{equation}
In particular the complete weight at a target root vector $v$ is
\begin{equation}\label{eq:weight}
 \lambda-\sum_{i,a}v_i(a)\alpha_i.
\end{equation}
This fixes all null-root shifts relative to the chosen highest weight.
It is the complete-weight convention discussed in
\cite[Remark 7.4]{Sil26}, applied here uniformly to all periods.

\begin{theorem}\label{thm:main}
For every simple $L_\infty(\sm)\in\Oint$ and every $p\ge2$, with the
conventions above, there are finitely many dominant complete monomials
$\topm_\nu$ and integers $h_\nu\ge0$ such that
\begin{equation}\label{eq:main}
 \ph\bigl(\ch L_\infty(\sm)\bigr)
 =\sum_\nu h_\nu\,\ch L_p(\topm_\nu).
\end{equation}
Thus the folded character is the character of the actual module
$\bigoplus_\nu L_p(\topm_\nu)^{\oplus h_\nu}$.
The simple module $L_p(\topm)$ occurs with multiplicity one in
this expansion. All other highest monomials have the
form $\topm\Aroot^{-v'}$ with $v'\ne0$ and dominant $Y$-part.
The coefficients are given by the intersection-complex multiplicities
in Theorem~\ref{thm:geometric}.
\end{theorem}

The proof establishes a finite positive expansion, without constructing a
toroidal action on the original source vector space or an exact functor
between the two module categories. Finite-length source objects satisfy
the same conclusion by additivity. No assertion about arbitrary
infinite-length objects or infinite direct sums is needed.

\subsection{The geometric comparison}

We state the geometric result using notation that will be defined in
Section~\ref{sec:geometry}. For a finite graph $Q$ and a finite graded
framing $W$, write $X_Q(W)$ for the stabilized affine graded quiver variety,
$\cP_v^Q$ for the proper direct image of the constant complex on the
smooth stable variety, shifted by its dimension, and $\cI_{v'}^Q$ for
the intersection complex of a regular-stratum closure. For a smooth
stratum $S$, our normalization is
$\IC(\overline S)|_S=\Q_S[\dim S]$; the intersection complex is the
middle extension of this shifted constant sheaf across the
boundary. Here $[k]$ denotes cohomological shift.
The finite set of regular-stratum labels is denoted by $\mathcal R_Q(W)$;
the label $0$ is the origin and $\cI_0^Q=\Q_{\{0\}}$.

Let $\Wt$ be the framing with dimension vector $\widetilde w$ and set
$W=\rho\Wt$. A lifted vertex $i+np$, with $0\le i<p$, has deck index
$n$. Let $T=\C^*$ act on this framing block by $z^n$ and on a doubled
arrow $h$ by $z^{-\epsilon(h)}$, where $\epsilon(h)$ is its deck
increment. The framing maps transform in the corresponding way, as in
\eqref{eq:action}. Put $X=X_{Q_p}(W)$ and let
$X^+\xrightarrow{\,p^+\,}(X^T)_{\red}$ be the limit map as $z\to0$,
with inclusion $j^+:X^+\hookrightarrow X$.

\begin{theorem}\label{thm:geometric}
For every nonzero finite graded framing $\Wt$ on the line and every
period $p\ge2$, the deck action has the following properties.
\begin{enumerate}
\item There is a finite source interval $J_0$, depending only on $\Wt$,
such that extension by zero and pushdown give canonical isomorphisms
\begin{equation}\label{eq:main-fixed}
 X_J(\Wt)\cong\Xt(\Wt):=X_{J_0}(\Wt)
 \cong (X^T)_{\red}\qquad (J\supset J_0,\ J\text{ a finite interval}).
\end{equation}
The isomorphisms for different $J$ identify the source regular strata;
pushdown identifies the source and target origins.
\item For every finite target root vector $v$, a finite interval
$J(v)\supset J_0$ contains all nonempty stable lifts of $v$, and
hyperbolic restriction $\cH=(p^+)_!(j^+)^*$ satisfies
\begin{equation}\label{eq:main-standard}
 \cH(\cP_v^{Q_p})\cong
 \bigoplus_{\rho\widetilde v=v}
 \cP_{\widetilde v}^{J(v)}[s(\widetilde v)]
\end{equation}
on $\Xt(\Wt)$, where the sum runs over the nonempty stable lifts
and is finite. The shift
$s(\widetilde v)=r^-(\widetilde v)-r^+(\widetilde v)$ is the difference
between the negative and positive normal-weight dimensions along the
corresponding fixed stable variety. The isomorphism is noncanonical and
is taken in the ordinary constructible derived category.
\item For every $v'\in\mathcal R_{Q_p}(W)$, the complex
$\cH(\cI_{v'}^{Q_p})$ is a finite direct sum of shifts of the
source regular-stratum intersection complexes. In particular,
\begin{equation}\label{eq:main-h}
 h_{v'}(t)=\sum_k
 [\cH(\cI_{v'}^{Q_p}):\Q_{\{0\}}[k]]t^k
 \in\N[t,t^{-1}],\qquad h_0(t)=1,
\end{equation}
and these polynomials do not depend on a sufficiently large source
interval. In Theorem~\ref{thm:main}, the simple module with highest
monomial $\topm\Aroot^{-v'}$ occurs with multiplicity $h_{v'}(1)$,
for $v'\in\mathcal R_{Q_p}(W)$.
\end{enumerate}
\end{theorem}

The noncanonical splitting in the second assertion suffices for
the third: the multiplicity of each shifted simple intersection
complex is determined by the isomorphism class of the restricted
complex, independently of the chosen splitting. We do not need
a functorial choice of this direct-sum isomorphism.

The framing decomposition, not merely its pushdown $W$, enters the deck
action and therefore the multiplicities. Formula~\eqref{eq:main-standard}
also gives the shifted graded coefficient identity
\eqref{eq:graded}. The shifts need not vanish, so this does not assert
positivity for unshifted folding of $(q,t)$-characters. Positivity of
ordinary simple-character multiplicities follows by setting $t=1$.

Section~\ref{sec:geometry} recalls the character formula and constructs
the common affine source model. Section~\ref{sec:deck} proves the
stable and affine fixed-locus identifications. Section~\ref{sec:proof}
proves the direct-sum formula and its intersection-complex consequence,
then compares every complete monomial. The finite source interval may
grow with the coefficient being computed; the base and the family
$h_{v'}(t)$ remain fixed.

For reference, the principal notation used in the geometric argument is
collected below; its precise definitions are given in the indicated
sections.
\begin{center}
\small
\setlength{\tabcolsep}{5pt}
\renewcommand{\arraystretch}{1.08}
\begin{tabular}{@{}lll@{}}
\hline
Notation & Meaning & Section\\
\hline
$\Uinf,\ \Up$ & source and target quantum algebras & 1\\
$\Oint$ & integrable category of source modules & 1\\
$\Qt,\ Q_p$ & infinite line and its period-$p$ quotient & 1\\
$Y_{i,a},\ \ch$ & $\ell$-weight variable and $q$-character & 1\\
$\rho,\ \Phi_p$ & vertex pushdown and character folding & 1\\
$\sm,\ \topm,\ \Aroot_{i,a}$ & complete highest and root monomials & 1\\
$\widetilde\lambda,\ \lambda$ & complete ordinary highest weights & 1\\
$\Vt,\ V,\ \widetilde v,\ v$ & source/target graded vertex spaces and dimensions & 2\\
$\Wt,\ W,\ \widetilde w,\ w$ & source/target framings and dimensions & 1, 2\\
$C_q,\ a_{ij}$ & quantum Cartan operator and edge multiplicities & 2\\
$B_h,\ \alpha_i,\ \beta_i$ & graded quiver and framing maps & 2\\
$\M_Q^\bullet,\ \M_{0,Q}^\bullet$ & stable and affine graded quiver varieties & 2\\
$X_Q(W),\ \Xt(\Wt),\ \pi_V$ & stabilized affine varieties and projective map & 2\\
$J_0,\ J(v)$ & fixed base interval and coefficient interval & 2\\
$\mathcal R_Q(W)$ & regular-stratum labels & 2\\
$\cP_v^Q,\ \cI_{v'}^Q$ & standard and intersection complexes & 2\\
$a^Q_{v,v';W}(t)$ & standard-complex multiplicity polynomial & 2\\
$T,\ \epsilon(h)$ & deck torus and deck increment of an arrow & 3\\
$X^+,\ j^+,\ p^+$ & attracting locus, inclusion and limit map & 4\\
$\cH,\ s(\widetilde v)$ & hyperbolic restriction and shift & 4\\
$h_{v'}(t)$ & origin multiplicity polynomial & 4\\
\hline
\end{tabular}
\end{center}

If $\Wt=0$, the source simple is the one-dimensional trivial module, so
\eqref{eq:main} is immediate with $\lambda=0$. An allowed change of the
complete highest weight makes the same one-dimensional twist by a weight annihilated by every simple coroot
on the target. We henceforth assume $\Wt\ne0$.

\section{Graded quiver varieties and finite source models}\label{sec:geometry}

\subsection{The geometric character formula}

We use the graded quiver varieties of \cite[Section~3.1]{Nak11} for a finite
graph $Q$ without loops, allowing cycles and parallel edges.
The graded spaces $V$ and $W$ have finite support in $I\times\C^*$.
The framing $W$ records the highest monomial, while the dimension
vector of $V$ records a root lowering. Only the bases of $V$ are
changed in the quotient; the framing spaces remain fixed.
All structure maps lower the spectral parameter by $q^{-1}$:
\begin{align*}
 B_h(a)&:V_{o(h)}(a)\longrightarrow V_{t(h)}(aq^{-1}),\\
 \alpha_i(a)&:W_i(a)\longrightarrow V_i(aq^{-1}),&
 \beta_i(a)&:V_i(a)\longrightarrow W_i(aq^{-1}).
\end{align*}
Choose signs $\eta(h)=-\eta(\bar h)\in\{1,-1\}$, where $\bar h$ is the
reverse of $h$. The moment equations are
\begin{equation}\label{eq:moment}
 \sum_{h:\,t(h)=i}\eta(h)B_h(aq^{-1})B_{\bar h}(a)
 +\alpha_i(aq^{-1})\beta_i(a)=0.
\end{equation}
\begin{definition}
Write $\Lambda_Q^\bullet(V,W)$ for the solution set of
\eqref{eq:moment}. A point $(B,\alpha,\beta)$ is stable if
\[
 S\subset V,\quad
 B_h(a)S_{o(h)}(a)\subset S_{t(h)}(aq^{-1})\ \text{for all }h,a,
 \quad S\subset\ker\beta\quad\Longrightarrow\quad S=0
\]
for graded subspaces $S$. With $G_V=\prod_{i,a}\GL(V_i(a))$, define
\[
 \M_Q^\bullet(V,W)=\Lambda_Q^\bullet(V,W)^{\mathrm{st}}/G_V,
 \qquad
 \M_{0,Q}^\bullet(V,W)=\Lambda_Q^\bullet(V,W)//G_V .
\]
\end{definition}
The gauge action on stable data is free. The stable quotient is
smooth, with a projective morphism
\begin{equation}\label{eq:pi}
 \pi_V:\M_Q^\bullet(V,W)\longrightarrow
 \M_{0,Q}^\bullet(V,W)\subset X_Q(W),
 \qquad
 X_Q(W)=\bigcup_V\M_{0,Q}^\bullet(V,W).
\end{equation}
The stable quotient parametrizes the maps up to change of basis in
$V$; the affine quotient records their polynomial invariants. The
union in \eqref{eq:pi} is the stabilized affine variety, not a disjoint
union over $V$. All affine varieties below are reduced.

Let $a_{ij}$ be the number of unoriented edges joining $i$ and $j$.
The quantum Cartan operator on dimension vectors is
\begin{equation}\label{eq:Cq}
 (C_qv)_i(a)=v_i(aq^{-1})+v_i(aq)-\sum_j a_{ij}v_j(a).
\end{equation}
Thus $w-C_qv$ is precisely the $Y$-exponent vector of
$\topm\Aroot^{-v}$. Denote the operators for the line and cycle by
$C_q^{\Qt}$ and $C_q^{Q_p}$, respectively. For every finite vector
$\widetilde v$, the covering, with edge multiplicities retained, gives
\begin{align*}
 (\rho C_q^{\Qt}\widetilde v)_{\bar i}(a)
 &=\sum_{i\equiv\bar i}
 \bigl(\widetilde v_i(aq^{-1})+\widetilde v_i(aq)
       -\widetilde v_{i-1}(a)-\widetilde v_{i+1}(a)\bigr)\\
 &=(C_q^{Q_p}\rho\widetilde v)_{\bar i}(a).
\end{align*}
For $p=2$ the last two sums both equal
$(\rho\widetilde v)_{\overline{i+1}}(a)$.
Hence $\rho(\widetilde w-C_q^{\Qt}\widetilde v)
=w-C_q^{Q_p}\rho\widetilde v$.

We recall the specific geometric facts needed from
\cite[Sections~3.1--3.4, (3.6)--(3.10)]{Nak11}.
The affine coordinate ring is generated by matrix coefficients of framed
paths $\beta B\cdots B\alpha$. Traces of nonempty closed $B$-paths vanish:
each arrow strictly lowers the spectral degree, and $q$ is not a root of
unity. There is a finite regular-stratum decomposition
\begin{equation}\label{eq:strata}
 X_Q(W)=\bigsqcup_{v'\in\mathcal R_Q(W)}
 \M_{0,Q}^{\bullet,\reg}(V',W).
\end{equation}
Each point has a unique regular-core dimension vector $v'$. The map
$\pi_{V'}$ is an isomorphism over this regular stratum, and its
nonemptiness implies $w-C_qv'\ge0$.

For $d_v=\dim\M_Q^\bullet(V,W)$, put
\begin{equation}\label{eq:complexes}
 \cP_v^Q=(\pi_V)_*\Q_{\M_Q^\bullet(V,W)}[d_v],
 \qquad
 \cI_{v'}^Q=\IC\!\left(
 \overline{\M_{0,Q}^{\bullet,\reg}(V',W)}\right).
\end{equation}
Intersection complexes are perverse-normalized with constant rational
coefficients. Empty stable varieties contribute zero. The decomposition
theorem, together with Nakajima's identification of the simple summands
\cite[Section~3.3, before (3.15)]{Nak11}, gives precisely the regular-stratum
intersection complexes above, with no other supports or nontrivial
local systems. Hence
\begin{equation}\label{eq:decomp}
 [\cP_v^Q]=\sum_{v'\in\mathcal R_Q(W)}
 a^Q_{v,v';W}(t)[\cI_{v'}^Q],
 \qquad
 a^Q_{v,v';W}(t)\in\N[t,t^{-1}].
\end{equation}
This equality belongs to the \emph{split additive} group of semisimple
complexes, with $[K[1]]=t[K]$. It is not the triangulated Grothendieck
group, in which $[K[1]]=-[K]$. In particular the value at $t=1$ counts
all shifted summands with positive sign.

For the target graph we use Nakajima's general-graph character
theorem \cite[Remark 3.13 and Theorem 3.17]{Nak11}. It applies to
the grading above, including multiple edges, without a bipartiteness
assumption. For $p\ge3$ this is Hernandez's toroidal presentation
\cite[Section~4]{Her11}; for $p=2$ we use his convention
\eqref{eq:p2}. As explained before Remark 4.1 of \cite{Her11},
imposing the remaining current relations in the rank-two case
does not change the simple integrable representations in category
$\mathcal O$. Only the correspondence of highest $\ell$-weight simples
and their characters is used here. The full-weight conventions are
those of \cite[Section~1.3]{Nak01}.

\begin{proposition}\label{prop:characters}
The number $a^Q_{v,0;W}(1)$ is the coefficient at relative root vector $v$
in the character of the actual simple module $L_Q(W)$.
More generally, for $v'\in\mathcal R_Q(W)$ set
\[
 w'=w-C_qv',\qquad \topm_{v'}=\topm\Aroot^{-v'}.
\]
Then $a^Q_{v,v';W}(1)$ is the coefficient of the complete monomial
$\topm\Aroot^{-v}$ in $\ch L_Q(\topm_{v'})$. It is zero if
$v-v'$ has a negative entry.
\end{proposition}
\begin{proof}
Let $\ell_{W,0}$ be the functional dual to the origin
intersection complex in Nakajima's basis. Thus
\[
 \ell_{W,0}([\cI_u^Q[k]])=\delta_{u,0}t^k,
 \qquad
 \ell_{W,0}([\cP_v^Q])=a^Q_{v,0;W}(t).
\]
Here evaluation at a shifted complex means evaluation in the split
additive group. Write $[m]f$ for the coefficient of $m$ in $f$. By \cite[Theorem 3.17 and (3.18)]{Nak11},
\[
 [\topm\Aroot^{-v}]\ch L_Q(W)
  =\ell_{W,0}([\cP_v^Q])\big|_{t=1}
  =a^Q_{v,0;W}(1).
\]
For the second assertion, \cite[(3.15)]{Nak11} gives
$a^Q_{v,v';W}(t)=0$ when $v-v'\not\ge0$; empty stable varieties
contribute zero.
In the remaining case, extension by zero places the regular stratum
$S_{v'}$ inside $\M_{0,Q}^\bullet(V,W)$. Choose $x\in S_{v'}$ and set
$e=\dim S_{v'}$. Nakajima's transverse-slice theorem
\cite[Theorem 3.14]{Nak11} gives complex analytic neighborhoods
\[
 U\cong U_T\times U_\perp,
 \qquad
 \pi_v^{-1}(U)\cong U_T\times\pi_{v-v';W'}^{-1}(U_\perp),
 \qquad \dim U_T=e.
\]
The projection corresponds to $\operatorname{id}_{U_T}\times\pi_{v-v';W'}$,
and $S_{v'}\cap U$ corresponds to $U_T\times\{0\}$. In particular,
$d_v=e+d_{v-v';W'}$, so the normalized complexes satisfy
\begin{equation}\label{eq:normalized-slice}
 \begin{aligned}
 \cP_v^Q|_U&\cong\Q_{U_T}[e]\boxtimes
                      \bigl(\cP_{v-v';W'}^Q|_{U_\perp}\bigr),\\
 \cI_{v'}^Q|_U&\cong\Q_{U_T}[e]\boxtimes\Q_{\{0\}}.
 \end{aligned}
\end{equation}
Here $W'$ is the slice framing. On a stratum closure containing $x$,
the transverse label is $u-v'$; only $u=v'$ gives the origin.
Thus, comparing multiplicities for each $k$,
\[
 [\cP_v^Q|_U:\cI_{v'}^Q[k]|_U]
 =[\cP_{v-v';W'}^Q|_{U_\perp}:\Q_{\{0\}}[k]].
\]
Summing over $k$ with weight $t^k$ gives
\begin{equation}\label{eq:slice}
 a^Q_{v,v';W}(t)=a^Q_{v-v',0;W'}(t),
 \qquad a^Q_{v,v';W}(t)=0\quad\text{if }v-v'\not\ge0;
\end{equation}
see also \cite[Section~3.3]{Nak11}. The equality of dimensions in
\eqref{eq:normalized-slice} accounts for the absence of an extra shift.
Write $\lambda'=\lambda-\sum_{i,a}v'_i(a)\alpha_i$. The slice
simple has highest monomial $\topm_{v'}=\topm\Aroot^{-v'}$ and weight
$\lambda'$. For $v-v'\ge0$,
\[
 \topm_{v'}\Aroot^{-(v-v')}=\topm\Aroot^{-v},
 \qquad
 \lambda'-\sum_{i,a}(v_i(a)-v'_i(a))\alpha_i
 =\lambda-\sum_{i,a}v_i(a)\alpha_i .
\]
Using the first assertion for the slice framing $W'$ and
\eqref{eq:slice} at $t=1$, we obtain
\begin{align*}
 [\topm\Aroot^{-v}]\ch L_Q(\topm_{v'})
 &= [\topm_{v'}\Aroot^{-(v-v')}]\ch L_Q(W')\\
 &= a^Q_{v-v',0;W'}(1)=a^Q_{v,v';W}(1).
\end{align*}
If $v-v'\not\ge0$, both sides vanish by \eqref{eq:slice} and the
highest-root cone property.
\end{proof}

\begin{lemma}\label{lem:root-independent}
If a finitely supported integer root vector $c$ satisfies $C_qc=0$,
then $c=0$. Consequently, in a fixed highest root cone, the resulting
$Y$-monomial determines the finite root vector uniquely.
\end{lemma}
\begin{proof}
Work in a spectral coset containing a nonzero entry of $c$, and let $s$
be its highest occupied level. Then
\[
 0=(C_qc)_{i,s+1}=c_{i,s}\qquad\text{for every }i,
\]
a contradiction. Apply this to the difference of two root vectors.
\end{proof}

\subsection{A fixed affine base and varying finite Levi subalgebras}

Partition the spectral support of $\Wt$ into $q^\Z$-cosets. In each
coset $c$, choose a representative and write its framing levels as
integers in $[a_c,b_c]$. Define
\begin{equation}\label{eq:J0}
 R=\max_c(b_c-a_c),\qquad
 \supp_{\mathrm{spatial}}\Wt\subset[u_-,u_+],\qquad
 J_0=[u_--R-2,u_++R+2]\cap\Z.
\end{equation}
Only differences of spectral levels are used, so their chosen origins
have no effect. Two different finiteness statements are needed.
Dominance bounds the regular labels by the framing width $R$.
Stable lifts of a prescribed, possibly nondominant, vector are bounded
instead by its total dimension. The next two lemmas separate these
bounds; together they permit the affine base to remain fixed even
when the finite Levi interval increases.

\begin{lemma}\label{lem:dominant}
If $v\ge0$ has finite support and $w-C_qv\ge0$, its spectral levels in
coset $c$ lie in $[a_c+1,b_c-1]$. No root occurs in a coset without
framing. For a fixed finite target graph there are only finitely many
such $v$.
\end{lemma}
\begin{proof}
In a framing coset $c$, let $s$ be the highest occupied root level.
If $s\ge b_c$, then
\[
 (w-C_qv)_{i,s+1}=-v_{i,s}\ge0\qquad\text{for every }i,
\]
contrary to the choice of $s$. If $r$ is the lowest occupied root
level and $r\le a_c$, then similarly
\[
 (w-C_qv)_{i,r-1}=-v_{i,r}\ge0\quad\text{for all }i,
\]
a contradiction. If the coset has no framing, the highest occupied
level again gives $(w-C_qv)_{i,s+1}=-v_{i,s}$, so no root is possible.
At the remaining levels, dominance at $(i,s-1)$ gives
\begin{equation}\label{eq:bound-recursion}
 v_{i,s}\le w_{i,s-1}+\sum_j a_{ij}v_{j,s-1}-v_{i,s-2}
 \le w_{i,s-1}+\sum_j a_{ij}v_{j,s-1}.
\end{equation}
Write $A=(a_{ij})$, and let $v_s,w_s$ be the column vectors at level
$s$ in this coset. Since $v_s=0$ for $s\le a_c$, iteration gives the
coordinatewise bound
\begin{equation}\label{eq:dominant-bound}
 0\le v_s\le w_{s-1}+Av_{s-1}
 \le\sum_{r=0}^{s-a_c-1}A^r w_{s-1-r}
 \qquad(a_c+1\le s\le b_c-1).
\end{equation}
Put $B_{i,s}=(\sum_{r=0}^{s-a_c-1}A^rw_{s-1-r})_i$.
For a finite graph $Q$ the possible vectors in this coset belong to
\[
 \prod_{i\in I}\prod_{s=a_c+1}^{b_c-1}
 \{0,1,\ldots,B_{i,s}\}.
\]
If $\mathcal S$ is the finite set of framing cosets, the total
number of possible vectors is at most
\[
 \prod_{c\in\mathcal S}\prod_{i\in I}
 \prod_{s=a_c+1}^{b_c-1}(1+B_{i,s})<\infty ,
\]
with $B_{i,s}$ computed in the corresponding coset. This proves finiteness.
\end{proof}

\begin{lemma}\label{lem:cogeneration}
At stable data, every nonzero vector is detected by a path
$\beta B\cdots B$. If $\rho\widetilde v=v$ and the stable variety for
$\widetilde v$ is nonempty, the spatial support of $\widetilde v$ is at
distance at most $D-1$ from the spatial support of $\Wt$, where
$D=\sum_{i,a}v_i(a)$.
\end{lemma}
\begin{proof}
For a path $\gamma=(h_1,\ldots,h_k)$ beginning at $i$, write
$B_\gamma=B_{h_k}\cdots B_{h_1}$, with the spectral arguments understood.
The detection map at $(i,a)$ is
\begin{equation}\label{eq:detection-map}
 D_{i,a}:V_i(a)\longrightarrow
 \bigoplus_{\gamma:\,o(\gamma)=i}
 W_{t(\gamma)}(aq^{-|\gamma|-1}),
 \qquad x\longmapsto(\beta B_\gamma x)_\gamma .
\end{equation}
Only finitely many summands can be nonzero. Put
$K_i(a)=\ker D_{i,a}$ and $K=\bigoplus_{i,a}K_i(a)$. Concatenating an
arrow with a path gives
\[
 B_hK_{o(h)}(a)\subset K_{t(h)}(aq^{-1}),
 \qquad K\subset\ker\beta.
\]
Conversely, any graded $B$-invariant $S\subset\ker\beta$ satisfies
\[
 \beta B_\gamma(S)=0\quad\text{for every path }\gamma,
 \qquad S\subset K.
\]
Thus $K$ is the largest such subspace. Stability is equivalent to
\begin{equation}\label{eq:detection-injective}
 K=0\quad\Longleftrightarrow\quad
 D_{i,a}\text{ is injective for every }(i,a).
\end{equation}
If $\beta B_\gamma x\ne0$ and $|\gamma|=k$, write $i_j$ for the
vertex reached after $j$ arrows, $i_0=i$. Each intermediate vector is
nonzero:
\[
 x_j=B_{h_j}\cdots B_{h_1}x
 \in\widetilde V_{i_j}(aq^{-j})\setminus\{0\},
 \qquad 0\le j\le k,\quad x_0=x.
\]
The graded summands are distinct since $q$ is not a root of unity.
Moreover $\widetilde W_{i_k}(aq^{-k-1})\ne0$ and
$|i_j-i_{j-1}|=1$ for $1\le j\le k$. Consequently,
\[
 k+1\le\sum_{j=0}^k\dim\widetilde V_{i_j}(aq^{-j})
 \le D,\qquad
 \operatorname{dist}\bigl(i,\supp_{\mathrm{spatial}}\Wt\bigr)
 \le |i-i_k|\le k\le D-1 .
\]
This proves the support bound.
\end{proof}

\begin{lemma}\label{lem:common-base}
For every finite source chain $J\supset J_0$, extension by zero induces
a canonical isomorphism of reduced affine varieties
\begin{equation}\label{eq:common-base}
 X_J(\Wt)\cong\Xt(\Wt):=X_{J_0}(\Wt).
\end{equation}
These isomorphisms preserve framed-path coordinates, regular-core strata,
and the origin, and are compatible as $J$ increases.
\end{lemma}
\begin{proof}
A framed path with $k$ arrows and initial spectral level $s$ defines
\[
 \beta B_\gamma\alpha:
 \Wt_i(cq^s)\longrightarrow\Wt_j(cq^{s-k-2}).
\]
If this coordinate is nonzero, both framing blocks are nonzero, so
\begin{equation}\label{eq:framed-length-bound}
 a_c\le s-k-2<s\le b_c,
 \qquad k+2\le b_c-a_c\le R.
\end{equation}
Every vertex visited by the lifted path lies in
$[u_--R,u_++R]\subset J_0$. Extension by zero therefore preserves all
framed-path coordinates. Since they generate the affine rings, the
induced homomorphism and morphism are
\begin{equation}\label{eq:common-base-ring}
 \iota_J^*:\C[X_J(\Wt)]\twoheadrightarrow\C[X_{J_0}(\Wt)],
 \qquad \iota_J:X_{J_0}(\Wt)\hookrightarrow X_J(\Wt).
\end{equation}

Let $x\in X_J(\Wt)$ and represent its regular core by stable data of
dimension $\widetilde v'$. If $\widetilde v'_i(cq^s)\ne0$, dominance
and detection give a path of length $k$ ending at a nonzero framing
block, with
\[
 a_c+1\le s\le b_c-1,
 \qquad s-k-1\ge a_c,
 \qquad 0\le k\le s-a_c-1\le R-2.
\]
Consequently $\supp_{\mathrm{spatial}}\widetilde v'\subset J_0$.
If $R<2$, these inequalities instead force $\widetilde v'=0$.
We have shown, for closed points,
\[
 X_J(\Wt)(\mathbb C)=\iota_J\bigl(X_{J_0}(\Wt)(\mathbb C)\bigr),
 \qquad
 \ker\iota_J^*\subset\bigcap_{x\in X_J(\Wt)(\mathbb C)}
                      \mathfrak m_x=0 .
\]
The last equality uses reducedness and the Nullstellensatz. Thus
\[
 \ker\iota_J^*=0,\qquad
 \C[X_J(\Wt)]\xrightarrow[\ \iota_J^*\ ]{\sim}\C[X_{J_0}(\Wt)] .
\]
The same framed-path coordinates and regular-core dimensions are
preserved by extension by zero for every $J'\supset J$. Moreover
$\iota_J(0)=0$, since all framed-path coordinates vanish there.
This proves compatibility in \eqref{eq:common-base}.
\end{proof}

\begin{lemma}\label{lem:Levi}
Fix a finite source root vector $\widetilde v$. If a finite chain $J$
contains the support of $\widetilde v$ and $\widetilde w$, together with
an unused neighboring vertex on each side, then the coefficient of
$\sm\Aroot^{-\widetilde v}$ in the finite-Levi simple character equals
its complete coefficient in $\ch L_\infty(\sm)$.
\end{lemma}
\begin{proof}
Let $u$ be a highest $\ell$-weight vector, let $\mathcal U_J$ be the
$J$-Levi quantum loop subalgebra, and put
$L_J=\mathcal U_Ju\subset L_\infty(\sm)$.
This submodule is simple and finite-dimensional by
\cite[Theorem 3.8]{Her11}. Set
$\gamma_i=\sum_a\widetilde v_i(a)$ and $\gamma=\sum_i\gamma_i\alpha_i$.
The triangular decomposition expresses the weight space as a span of
negative-current words. For any such word contributing at this weight,
\begin{equation}\label{eq:Levi-words}
 x^-_{i_1,r_1}\cdots x^-_{i_N,r_N}u
 \in L_\infty(\sm)_{\widetilde\lambda-\gamma},
 \qquad
 \sum_{k=1}^{N}\alpha_{i_k}=\gamma
 \ \Longrightarrow\
 \#\{k:i_k=i\}=\gamma_i.
\end{equation}
The implication follows from linear independence of the simple roots
of the line. Hence all $i_k$ lie in $\supp\gamma\subset J$, and
\[
 L_\infty(\sm)_{\widetilde\lambda-\gamma}
 =(L_J)_{\widetilde\lambda-\gamma}.
\]
For $j\notin J$ and $i\in\supp\gamma$, the unused boundary vertices
ensure $a_{ji}=0$. Write $\Psi_j^\pm(z)$ for the highest eigenvalues
of the Cartan currents. The Drinfeld relations and
\eqref{eq:Levi-words} give
\begin{align*}
 [\phi_j^\pm(z),x^-_{i,r}]&=0,\\
 \phi_j^\pm(z)x^-_{i_1,r_1}\cdots x^-_{i_N,r_N}u
 &=\Psi_j^\pm(z)x^-_{i_1,r_1}\cdots x^-_{i_N,r_N}u .
\end{align*}
The outside currents therefore act by their highest eigenvalues
throughout this weight space, while the inside currents act as on
$L_J$. Extending its monomial labels by these outside factors gives
\[
 (L_\infty(\sm))_{\sm\Aroot^{-\widetilde v}}
 =(L_J)_{\sm\Aroot^{-\widetilde v}}.
\]
This is the stabilization in \cite[Proposition 3.11]{Her11}.
Taking dimensions proves the lemma.
\end{proof}

A single finite Levi does not contain the entire infinite-source character.
What remains fixed is the affine base \eqref{eq:common-base}.
For an arbitrary finite target $v$ of total dimension $D$, we may use the finite chain
\begin{equation}\label{eq:Jv}
 J(v)=\operatorname{hull}\!\left(
 J_0,\,[u_--D-2,u_++D+2]\cap\Z\right).
\end{equation}
By Lemma~\ref{lem:cogeneration}, it contains every nonempty stable lift
of $v$ and the necessary empty boundary neighbors. There are only
finitely many such lifts: their spatial support is bounded, their
spectral support is prescribed by $v$, and their entries sum to those
of $v$. All their standard complexes live on the same $\Xt(\Wt)$.

\section{The deck torus and its fixed loci}\label{sec:deck}

\subsection{The action and the stable fixed varieties}

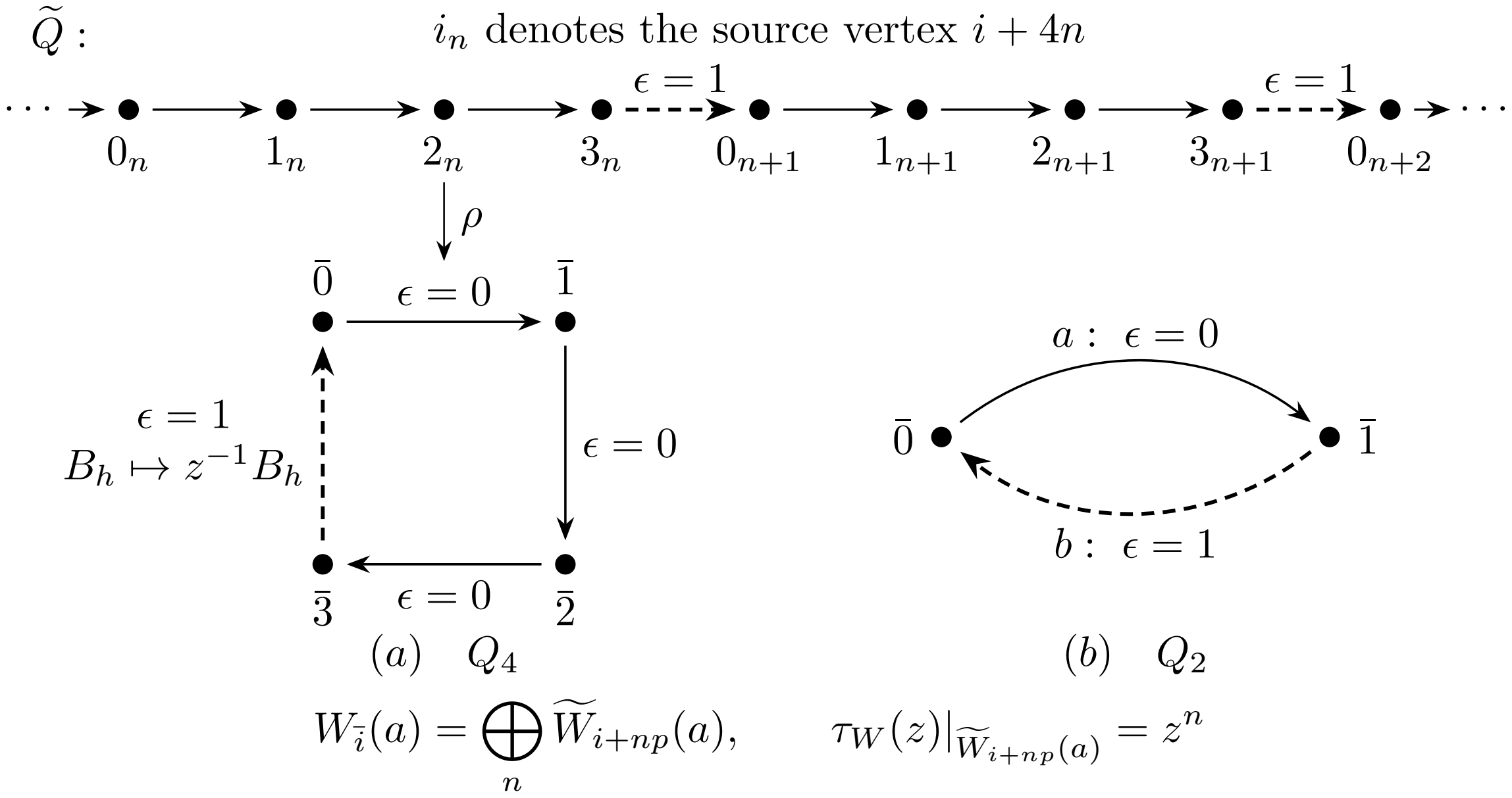
\begin{figure}[tbp]
\centering
\InlineFigure{%
\begin{tikzpicture}[x=1cm,y=1cm,>=Stealth,
  vertex/.style={circle,fill=black,inner sep=1.7pt},
  edge/.style={->,line width=.55pt,shorten >=3pt,shorten <=3pt},
  seam/.style={edge,densely dashed,line width=.9pt},
  every node/.style={font=\small}]
  \foreach \name/\x/\lab in {u0/-5.2/{0_n},u1/-3.9/{1_n},u2/-2.6/{2_n},u3/-1.3/{3_n},u4/0/{0_{n+1}},u5/1.3/{1_{n+1}},u6/2.6/{2_{n+1}},u7/3.9/{3_{n+1}},u8/5.2/{0_{n+2}}}
    \node[vertex,label=below:{$\lab$}] (\name) at (\x,3.2) {};
  \node at (-6,3.2) {$\cdots$};
  \node at (6,3.2) {$\cdots$};
  \draw[edge] (-5.8,3.2)--(u0);
  \draw[edge] (u0)--(u1); \draw[edge] (u1)--(u2);
  \draw[edge] (u2)--(u3);
  \draw[seam] (u3)--node[above] {$\epsilon=1$}(u4);
  \draw[edge] (u4)--(u5); \draw[edge] (u5)--(u6);
  \draw[edge] (u6)--(u7);
  \draw[seam] (u7)--node[above] {$\epsilon=1$}(u8);
  \draw[edge] (u8)--(5.8,3.2);
  \node[anchor=east] at (-5.4,3.85) {$\widetilde Q:$};
  \node at (0,3.85) {$i_n\text{ denotes the source vertex }i+4n$};
  \draw[->] (-2.6,2.6)--node[right] {$\rho$}(-2.6,1.95);
  \node[vertex,label=above:{$\bar0$}] (q0) at (-3.6,1.45) {};
  \node[vertex,label=above:{$\bar1$}] (q1) at (-1.6,1.45) {};
  \node[vertex,label=below:{$\bar2$}] (q2) at (-1.6,-.55) {};
  \node[vertex,label=below:{$\bar3$}] (q3) at (-3.6,-.55) {};
  \draw[edge] (q0)--node[above] {$\epsilon=0$}(q1);
  \draw[edge] (q1)--node[right] {$\epsilon=0$}(q2);
  \draw[edge] (q2)--node[below] {$\epsilon=0$}(q3);
  \draw[seam] (q3)--node[left,align=center] {$\epsilon=1$\\$B_h\mapsto z^{-1}B_h$}(q0);
  \node at (-2.6,-1.3) {$(a)\quad Q_4$};
  \node[vertex,label=left:{$\bar0$}] (d0) at (1.5,.5) {};
  \node[vertex,label=right:{$\bar1$}] (d1) at (4.7,.5) {};
  \draw[edge] (d0) to[bend left=38] node[above] {$a:\ \epsilon=0$} (d1);
  \draw[seam] (d1) to[bend left=38] node[below] {$b:\ \epsilon=1$} (d0);
  \node at (3.1,-1.3) {$(b)\quad Q_2$};
  \node at (0,-2.05)
    {$W_{\bar i}(a)=\displaystyle\bigoplus_n\widetilde W_{i+np}(a),
    \qquad \tau_W(z)|_{\widetilde W_{i+np}(a)}=z^n$};
\end{tikzpicture}
}%
\caption{The line covering of $Q_4$ and the two-edge quotient $Q_2$;
dashed arrows cross the seam.}
\label{fig:deck-cover}
\end{figure}

Choose representatives $0,\ldots,p-1$ for the target vertices.
For every directed edge $h$, let $\epsilon(h)$ be the change of deck
index along its lift. Thus the forward seam $p-1\to0$ has degree $1$,
its reverse has degree $-1$, and the other edges have degree $0$.
Always $\epsilon(\bar h)=-\epsilon(h)$; see
Figure~\ref{fig:deck-cover}. Specify the framing decomposition and its torus action by
\begin{equation}\label{eq:framing-action}
 W_{\bar i}(a)=\bigoplus_{n\in\Z}\widetilde W_{i+np}(a),
 \qquad
 \tau_W(z)|_{\widetilde W_{i+np}(a)}=z^n,
 \qquad z\in T=\C^*.
\end{equation}
The external deck action on the target data is
\begin{equation}\label{eq:action}
 z\cdot(B_h,\alpha,\beta)
 =\bigl(z^{-\epsilon(h)}B_h,
        \alpha\tau_W(z)^{-1},\tau_W(z)\beta\bigr).
\end{equation}
This is an action on the space of data; it is not asserted to be an
automorphism of an individual quiver representation.

\begin{proposition}\label{prop:stable-fixed}
The action \eqref{eq:action} preserves the moment equations and stability,
commutes with the gauge group, and induces an isomorphism of varieties
\begin{equation}\label{eq:stable-fixed}
 \M_{Q_p}^\bullet(V,W)^T
 \cong\bigsqcup_{\rho\widetilde v=v}
 \M_{J(v)}^\bullet(\Vt,\Wt).
\end{equation}
Only nonempty stable lifts are included, so the disjoint union is finite.
\end{proposition}
\begin{proof}
Write $x=(B,\alpha,\beta)$ and let $\mu_i(a)$ denote the left side
of \eqref{eq:moment}. Direct substitution gives
\begin{align*}
 \mu_i(a;z\cdot x)
 &=\sum_{h:\,t(h)=i}\eta(h)
 z^{-\epsilon(h)-\epsilon(\bar h)}B_h(aq^{-1})B_{\bar h}(a)
   +\alpha_i(aq^{-1})\tau_W(z)^{-1}\tau_W(z)\beta_i(a)\\
 &=\mu_i(a;x).
\end{align*}
Moreover $z^{-\epsilon(h)}B_h$ has the same invariant subspaces as
$B_h$, and $\ker(\tau_W(z)\beta)=\ker\beta$. Thus stability is
preserved. The external factors commute with change of basis in $V$.

At a fixed stable point the orbit of $x$ is a $G_V$-torsor over
its image in the stable quotient. The orbit map $G_V\to G_Vx$
is an isomorphism, so
\[
 g(z)=(G_V\xrightarrow{\sim}G_Vx)^{-1}(z\cdot x)
\]
is algebraic and unique. Since $T$ commutes with $G_V$,
\[
 (z_1z_2)\cdot x=g(z_2)g(z_1)\cdot x
                  =g(z_1)g(z_2)\cdot x .
\]
The second equality follows by interchanging $z_1,z_2$;
freeness gives $g(z_1z_2)=g(z_1)g(z_2)$ and $g(1)=1$. In blocks, the fixed equations
are
\begin{equation}\label{eq:gauge-fixed-equations}
 \begin{aligned}
 g_{t(h)}(z)B_hg_{o(h)}(z)^{-1}&=z^{-\epsilon(h)}B_h,\\
 g_i(z)\alpha_i&=\alpha_i\tau_W(z)^{-1},&
 \beta_i g_i(z)^{-1}&=\tau_W(z)\beta_i.
 \end{aligned}
\end{equation}
Write $V_i(a)=\bigoplus_nV_i(a,n)$, where $g(z)$ acts by $z^{-n}$.
For a $B_h$ block from degree $n$ to degree $m$, the first equation
reads $z^{n-m}B_h=z^{-\epsilon(h)}B_h$; a nonzero block therefore
satisfies $m=n+\epsilon(h)$. The other two equations give $m=n$.
Thus
\begin{align}
 B_h &:V_{o(h)}(a,n)\longrightarrow
 V_{t(h)}(aq^{-1},n+\epsilon(h)),\label{eq:lifted-maps}\\
 \alpha &:W_i(a,n)\longrightarrow V_i(aq^{-1},n),&
 \beta &:V_i(a,n)\longrightarrow W_i(aq^{-1},n).\notag
\end{align}
These are precisely the covering-line maps, with the same moment
relations in each deck degree.

For a path $\gamma$, put $\epsilon(\gamma)=\sum_{h\in\gamma}\epsilon(h)$.
On pushed-down data,
\[
 \beta B_\gamma\bigl(V_i(a,n)\bigr)
 \subset W_{t(\gamma)}(aq^{-|\gamma|-1},n+\epsilon(\gamma)).
\]
Distinct input degrees land in distinct framing summands. Hence the
detection kernel from \eqref{eq:detection-map} decomposes as
\begin{equation}\label{eq:deck-kernel}
 K=\bigcap_\gamma\ker(\beta B_\gamma)
   =\bigoplus_n\bigcap_\gamma
        \ker\!\left(\beta B_\gamma|_{V(\cdot,n)}\right).
\end{equation}
By \eqref{eq:detection-injective}, $K=0$ holds downstairs exactly when
it holds for the lift. This verifies stability even against subspaces
that initially mix deck degrees.

Over the fixed locus the equivariant tautological bundles split as
$\mathcal V_{i,a}=\bigoplus_n\mathcal V_{i,a,n}$ into character
subbundles with locally constant ranks. At a lift $\widetilde x$,
pushdown followed by this splitting recovers
\[
 \bigoplus_n\widetilde V_{i+np}(a)
   \longmapsto (\widetilde V_{i+np}(a))_{n\in\Z},
\]
with the maps given by \eqref{eq:lifted-maps}. Conversely, splitting
and then forgetting the deck decomposition recovers the original
gauge class. Write $\mathrm{push}$ and $\mathrm{lift}$ for the
two algebraic maps defined by these operations. On their respective
domains,
\[
 \mathrm{lift}\circ\mathrm{push}=\operatorname{id},\qquad
 \mathrm{push}\circ\mathrm{lift}=\operatorname{id}.
\]
Here the framing fixes the deck degrees, so no translation quotient
remains; compare \cite[Theorem 6.3]{BF23}.
By Lemma~\ref{lem:cogeneration}, the possible lifted vectors satisfy
\[
 \supp_{\mathrm{spatial}}\widetilde v\subset J(v),\quad
 0\le\widetilde v_i(a)\le v_{\bar i}(a),\quad
 \sum_{i\equiv\bar i\ (p)}\widetilde v_i(a)=v_{\bar i}(a).
\]
The index set of nonzero entries and every entry are bounded,
so the nonempty lifts are finite in number.
\end{proof}

For $p=2$, take two distinct edges $a:0\to1$ and $b:1\to0$.
Give $a,\bar a$ degree zero and $b,\bar b$ degrees $1,-1$.
The cover is
\[
 \cdots\;0_n\xleftrightarrow{\ a\ }1_n
 \xleftrightarrow{\ b\ }0_{n+1}
 \xleftrightarrow{\ a\ }1_{n+1}\;\cdots.
\]
It is the ordinary line, with the two edge labels alternating.
Both reverse-arrow pairs remain in the moment map. This explains
geometrically why \eqref{eq:root} has two neighboring factors and why
no simple-graph or distinct-neighbor assumption enters the proof.
Figure~\ref{fig:deck-cover} omits the reverse arrows, whose degrees are
$-\epsilon(h)$ and whose external factors are $z^{\epsilon(h)}$.
Pushdown preserves the spectral label.

\subsection{The reduced affine fixed base}

From now on the affine fixed locus means its reduced variety:
$X^T=(X^T)_{\red}$. Stable fixed varieties are smooth, but an affine
fixed subscheme need not be reduced. Constructible sheaves and mixed
Hodge modules depend only on the reduced underlying variety.

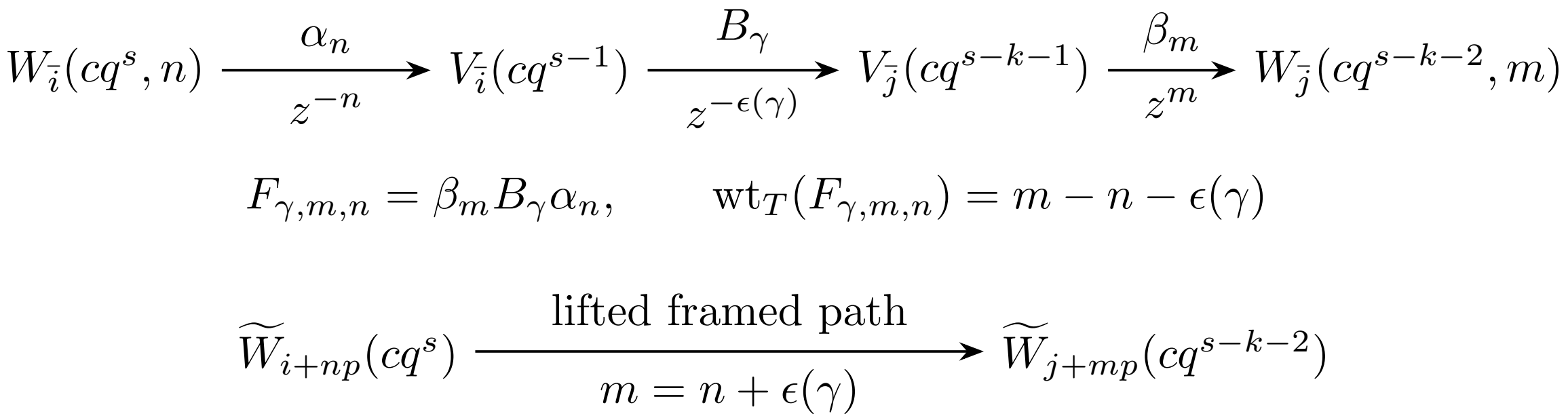
\begin{figure}[tbp]
\centering
\InlineFigure{%
\begin{tikzpicture}[x=1cm,y=1cm,>=Stealth,
  every node/.style={font=\small,align=center},
  map/.style={->,line width=.55pt}]
  \node (Wn) at (-5.1,0) {$W_{\bar i}(cq^s,n)$};
  \node (Vi) at (-1.7,0) {$V_{\bar i}(cq^{s-1})$};
  \node (Vj) at (1.7,0) {$V_{\bar j}(cq^{s-k-1})$};
  \node (Wm) at (5.1,0) {$W_{\bar j}(cq^{s-k-2},m)$};
  \draw[map] (Wn)--node[above] {$\alpha_n$}
    node[below] {$z^{-n}$}(Vi);
  \draw[map] (Vi)--node[above] {$B_\gamma$}
    node[below] {$z^{-\epsilon(\gamma)}$}(Vj);
  \draw[map] (Vj)--node[above] {$\beta_m$}
    node[below] {$z^m$}(Wm);
  \node at (0,-1)
    {$F_{\gamma,m,n}=\beta_m B_\gamma\alpha_n,
      \qquad\mathrm{wt}_T(F_{\gamma,m,n})=m-n-\epsilon(\gamma)$};
  \node (Ws) at (-3.2,-2.2)
    {$\widetilde W_{i+np}(cq^s)$};
  \node (Wt) at (3.2,-2.2)
    {$\widetilde W_{j+mp}(cq^{s-k-2})$};
  \draw[map] (Ws)--node[above] {lifted framed path}
    node[below] {$m=n+\epsilon(\gamma)$}(Wt);
\end{tikzpicture}
}%
\caption{Deck weights and spectral shifts along a framed path and its lift.}
\label{fig:framed-path}
\end{figure}

\begin{proposition}\label{prop:affine-fixed}
Pushdown induces a canonical isomorphism
\begin{equation}\label{eq:affine-fixed}
 \Xt(\Wt)\xrightarrow{\ \sim\ }
 \bigl(X_{Q_p}(W)^T\bigr)_{\red}.
\end{equation}
It identifies the source origin with the target origin.
\end{proposition}
\begin{proof}
Let $\mathcal A=\C[X]$ and use the grading
$\mathcal A_d=\{f:f(z\cdot x)=z^d f(x)\}$. The ideal of the fixed
subscheme is generated by all nonzero-weight functions. Therefore
\begin{equation}\label{eq:fixed-ring}
 I_T=\langle\mathcal A_d:d\ne0\rangle,
 \qquad
 \C[(X^T)_{\red}]=\mathcal A/\sqrt{I_T}.
\end{equation}
Indeed, a fixed point satisfies $(z^d-1)f(x)=0$ for every $z$; the
converse follows by applying this to homogeneous generators of
$\mathcal A$. This quotient is not the invariant ring $\mathcal A_0$.

The length bound \eqref{eq:framed-length-bound} gives finitely many
framed-path matrix coordinates and a $T$-equivariant closed embedding
$X\hookrightarrow E$. For a path $\gamma$ and framing degrees $n,m$,
put $F_{\gamma,m,n}=\operatorname{pr}_m\beta B_\gamma\alpha\operatorname{in}_n$,
where the projection and inclusion refer to the framing decomposition.
Substitution into
\eqref{eq:action} yields
\begin{equation}\label{eq:path-weight}
 F_{\gamma,m,n}(z\cdot x)
 =z^{m-n-\epsilon(\gamma)}F_{\gamma,m,n}(x),
 \qquad \epsilon(\gamma)=\sum_{h\in\gamma}\epsilon(h).
\end{equation}
Figure~\ref{fig:framed-path} separates this deck weight from the
spectral length. The labels below its upper-row arrows give the external torus factors;
a path with $k$ quiver arrows lowers the spectral exponent by $k+2$.
Let $\iota:\Xt(\Wt)\to X$ be pushdown. A target path has a unique
lift from a prescribed initial vertex, and on its matrix blocks
\begin{equation}\label{eq:path-pullback}
 \iota^*F_{\gamma,m,n}=
 \begin{cases}
 \widetilde\beta\widetilde B_{\widetilde\gamma}\widetilde\alpha,
     &m=n+\epsilon(\gamma),\\
 0,&m\ne n+\epsilon(\gamma).
 \end{cases}
\end{equation}
Every source coordinate occurs in the first line. Thus
$\iota^*:\mathcal A\twoheadrightarrow\C[\Xt(\Wt)]$ is surjective,
$\sqrt{I_T}\subset\ker\iota^*$, and \eqref{eq:fixed-ring} factors it as
\begin{equation}\label{eq:fixed-closed-immersion}
 \mathcal A/\sqrt{I_T}\twoheadrightarrow\C[\Xt(\Wt)],
 \qquad\Xt(\Wt)\hookrightarrow(X^T)_{\red}.
\end{equation}

For the reverse inclusion on closed points, let $x\in X^T$ have
regular-core dimension vector $v_0$. The regular stratum is $T$-stable
and $\pi_{V_0}$ is an equivariant isomorphism above it. If
$\pi_{V_0}^{-1}(x)=\{y\}$, then
\[
 \pi_{V_0}(z\cdot y)=z\cdot x=x
 \quad\Longrightarrow\quad z\cdot y=y.
\]
Proposition~\ref{prop:stable-fixed} lifts $y$ to the line, and
Lemma~\ref{lem:common-base} places its affine image in $\Xt(\Wt)$.
Hence
\[
 \iota(\Xt(\Wt)(\mathbb C))=(X^T)_{\red}(\mathbb C),
 \qquad
 \ker(\iota^*:\mathcal A/\sqrt{I_T}\to\C[\Xt(\Wt)])
  \subset\bigcap_{x\in(X^T)_{\red}(\mathbb C)}\mathfrak m_x=0 .
\]
This uses reducedness, not the invariant quotient. Together with
\eqref{eq:fixed-closed-immersion}, it gives
\[
 \iota^*:\mathcal A/\sqrt{I_T}\xrightarrow{\sim}\C[\Xt(\Wt)],
 \qquad \iota:\Xt(\Wt)\xrightarrow{\sim}(X^T)_{\red}.
\]
All framed-path coordinates vanish at the two origins, so
\eqref{eq:path-pullback} also gives $\iota(0)=0$.
\end{proof}

The uniqueness in this proof concerns $\pi_{V_0}$ at the regular core;
no uniqueness of stable preimages for larger dimension vectors is used.

\begin{remark}\label{rem:reduced}
Neither the invariant quotient nor the nonreduced fixed scheme can replace
the right side of \eqref{eq:affine-fixed}. For weights $1,-1$ on $\C^2$,
the fixed variety is a point whereas $\operatorname{Spec}\C[\C^2]^T$
is a line. For weights $-1,1,0$ on the quadratic cone $xy=z^2$, the
fixed subscheme is $\operatorname{Spec}\C[z]/(z^2)$, although its
reduction is a point. Such nilpotents contribute no additional origin
or intersection-complex multiplicity in our comparison.
\end{remark}

\section{Hyperbolic restriction and the coefficientwise proof}\label{sec:proof}

\subsection{The relative attracting filtration}

For $X=X_{Q_p}(W)$, define
\[
 X^+=\{x\in X:\lim_{z\to0}z\cdot x\text{ exists}\},
 \qquad j^+:X^+\hookrightarrow X,
 \qquad p^+:X^+\longrightarrow X^T.
\]
Write $E=\bigoplus_dE_d$ for the weight decomposition of the
equivariant affine embedding constructed above. Then
\begin{equation}\label{eq:affine-attractor}
 X^+=X\cap\bigoplus_{d\ge0}E_d,
 \qquad X^T=X\cap E_0,
 \qquad p^+=\operatorname{pr}_{E_0}|_{X^+}.
\end{equation}
The equalities are taken on reduced varieties. They show that $X^+$
is closed and that $p^+$ is a regular morphism. Using
\eqref{eq:affine-fixed}, define
\begin{equation}\label{eq:hyperbolic}
 \cH=(p^+)_!(j^+)^*:
 \Db(X,\Q)\longrightarrow\Db(\Xt(\Wt),\Q).
\end{equation}
Thus hyperbolic restriction first restricts to the attracting locus
and then takes compactly supported cohomology along its limit map;
the subscript $!$ denotes this compact-support pushforward.
Upstairs, the Bia\l{}ynicki--Birula theorem describes the attracting
strata as affine-space bundles over the fixed components. The issue
is to assemble their contributions into a direct sum of complexes,
not merely an Euler identity. Hyperbolic localization and its purity
properties are due to Braden \cite{Bra03}.

The argument follows Lusztig's closed-filtration method
\cite[Section~8.1.6]{Lus93}. The formulation in
\cite[Lemma 3.12]{FLX25} uses vector bundles and finite-field
$\ell$-adic sheaves. Here we work over $\C$ with mixed Hodge modules,
and the attracting bundles need only be locally trivial affine-space
bundles. The following proof checks these differences directly.
The analogous actual splitting for a framing action in
\cite[Lemma 3.11 and Section~4(iv)]{Nak13} is a precedent for the method,
not an identification of that action with our deck action.
For Lusztig's restriction functor on representation spaces, a related
semisimplicity theorem is proved in \cite[Proposition 2.10]{FLX23}. We
establish the required statement for the present deck action directly.

\begin{lemma}\label{lem:BB}
Let $\pi:\mathcal M\to X$ be one of the projective maps associated with a stable quiver
variety above, with $\mathcal M$ smooth of pure dimension $d$.
For a connected component $F$ of $\mathcal M^T$, let $r_F^+$ and
$r_F^-$ be the positive and negative normal-weight dimensions, and let
$\pi_F:F\to X^T$ be the restriction of $\pi$. After forgetting mixed
structures, there is a noncanonical isomorphism
\begin{equation}\label{eq:BB}
 \cH\bigl(\pi_*\Q_{\mathcal M}[d]\bigr)
 \cong\bigoplus_F
 (\pi_F)_*\Q_F[\dim F]\,[r_F^--r_F^+]
\end{equation}
in the ordinary constructible derived category.
\end{lemma}
\begin{proof}
The GIT relatively ample line bundle $\mathcal L$ is $T$-linearized,
since $T$ commutes with the gauge group. As $X$ is affine, for a
sufficiently large $m$ the finite $\C[X]$-module
$H^0(\mathcal M,\mathcal L^{\otimes m})$ has homogeneous
generators $s_1,\ldots,s_N$. They yield an equivariant closed embedding
\begin{equation}\label{eq:relative-embedding}
 \mathcal M\hookrightarrow X\times\PP(U),
 \qquad U=\bigoplus_\ell U_\ell.
\end{equation}
Its projective-coordinate charts form a $T$-invariant affine cover.
For $y\in\pi^{-1}(X^+)$, the orbit of $\pi(y)$ extends to
$\mathbb A^1$. The valuative criterion at $0\in\mathbb A^1$
applied to the commutative diagram
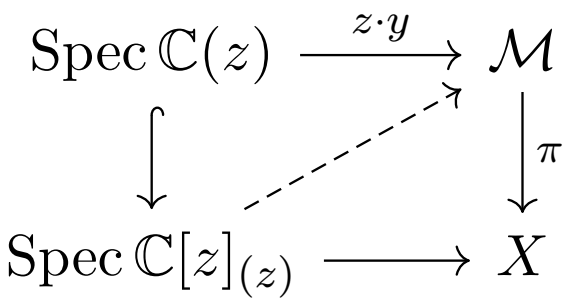
\[
 \begin{tikzcd}
  \operatorname{Spec}\mathbb C(z)\arrow[r,"z\cdot y"]\arrow[d,hook] &
      \mathcal M\arrow[d,"\pi"]\\
  \operatorname{Spec}\mathbb C[z]_{(z)}\arrow[r]\arrow[ur,dashed] &X
 \end{tikzcd}
\]
gives a unique extension of the upstairs orbit at $0$. Conversely,
if the upstairs limit exists, so does its image. Hence
\begin{equation}\label{eq:upstairs-attractor}
 \mathcal M^+=\pi^{-1}(X^+),
 \qquad
 \pi^T\circ p_{\mathcal M}=p^+\circ\pi^+,
\end{equation}
Here $\mathcal M^+$ has the induced closed-subvariety structure,
$\pi^+=\pi|_{\mathcal M^+}$, and $\pi^T=\pi|_{\mathcal M^T}$.
The map $p_{\mathcal M}(y)=\lim_{z\to0}z\cdot y$ in
\eqref{eq:upstairs-attractor} is a map of underlying point sets;
it need not be a morphism on this glued attracting locus.
Its restriction to each attracting stratum will be regular.

\begin{figure}[tbp]
\centering
\InlineFigure{%
\begin{tikzpicture}[x=1cm,y=1cm,>=Stealth,
  every node/.style={font=\small},
  map/.style={->,line width=.55pt}]
  \node (F) at (-4.5,2) {$\mathcal M^T$};
  \node (A) at (0,2) {$\mathcal M^+$};
  \node (M) at (4.5,2) {$\mathcal M=\M_{Q_p}^{\bullet}(V,W)$};
  \node (Xt) at (-4.5,0) {$\Xt(\Wt)\cong(X^T)_{\mathrm{red}}$};
  \node (Xp) at (0,0) {$X^+$};
  \node (X) at (4.5,0) {$X=X_{Q_p}(W)$};
  \draw[map,dashed] (A)--node[above] {$p_{\mathcal M}$}
    node[below] {set map}(F);
  \draw[map] (A)--node[above] {$j_{\mathcal M}$}(M);
  \draw[map] (Xp)--node[above] {$p^+$}(Xt);
  \draw[map] (Xp)--node[above] {$j^+$}(X);
  \draw[map] (F)--node[left] {$\pi^T$}(Xt);
  \draw[map] (A)--node[left] {$\pi^+$}(Xp);
  \draw[map] (M)--node[right] {$\pi_V$}(X);
  \node[align=center] at (-4.5,3)
    {fixed stable varieties\\$\rho\widetilde v=v$};
  \node[align=center] at (0,3)
    {attracting locus\\$z\to0$};
  \node at (4.5,3) {smooth stable variety};
  \node at (0,-.8)
    {$A_F=p_{\mathcal M}^{-1}(F)\longrightarrow F
      \quad\text{has fiber }\mathbb A^{r_F^+}$};
  \node at (0,-1.5)
    {$\cH=(p^+)_!(j^+)^*,\qquad
      s_F=\dim\mathcal M-\dim F-2r_F^+=r_F^- -r_F^+$};
\end{tikzpicture}
}%
\caption{Fixed and attracting varieties over the reduced affine fixed base;
the dashed arrow is a set map.}
\label{fig:fixed-attracting}
\end{figure}
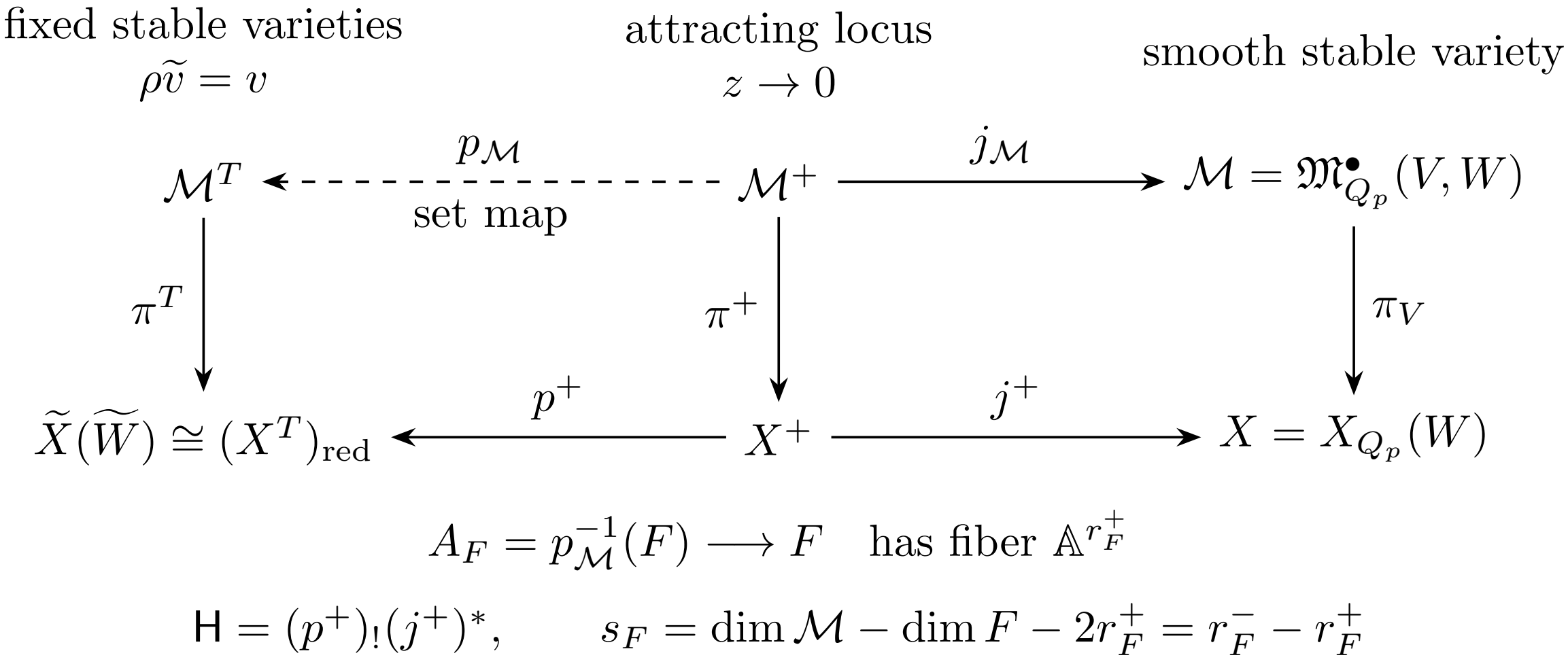

List the weights of $U$ as $c_1>\cdots>c_N$ and put
\begin{equation}\label{eq:BB-filtration}
 Z_0=\varnothing,
 \qquad
 Z_j=\mathcal M\cap\left(
 X^+\times\PP\!\left(\bigoplus_{\ell\ge c_j}U_\ell\right)\right).
\end{equation}
Then $Z_0\subset\cdots\subset Z_N=\mathcal M^+$ is a closed
filtration. For $u=\sum_\ell u_\ell$ with $[u]\in\PP(U)$, its limit is
$[u_{\ell_0}]$, where $\ell_0=\min\{\ell:u_\ell\ne0\}$.
Let $c(F)$ be the projective weight on a fixed component $F$ and
$A_F=p_{\mathcal M}^{-1}(F)$. Thus
\[
 U_j:=Z_j\setminus Z_{j-1}
 =\bigsqcup_{F:\,c(F)=c_j}A_F.
\]
On this difference the limit is the morphism
\[
 U_j\longrightarrow\mathcal M^T,\qquad
 (x,[u])\longmapsto(p^+(x),[u_{c_j}]).
\]
Its inverse images of the connected components $F$ are open and
closed in $U_j$. The smooth attracting-bundle theorem
\cite[Theorem 6.1]{Moz23} gives Zariski locally trivial maps
\begin{equation}\label{eq:attracting-factors}
 g_F:A_F\longrightarrow F,
 \qquad g_F^{-1}(y)\cong\C^{r_F^+},
 \qquad (p^+\circ\pi^+)|_{A_F}=\pi_F\circ g_F.
\end{equation}

We perform the following construction in the bounded derived
category of mixed Hodge modules on the relevant reduced varieties.
Here $\Q_Z$ denotes the constant Hodge complex with underlying
rational complex $\Q_Z$. The realization functor
$R=\operatorname{rat}:D^b\operatorname{MHM}(Y)\to D^b_c(Y,\Q)$
satisfies \cite{Sai90}
\[
 R f_!\cong f_!R,\quad R f_*\cong f_*R,\quad
 Rj^*\cong j^*R,\quad R\pH^n\cong\pH^n R .
\]
We retain Tate twists until the purity argument is complete.

Set $f=p^+\circ\pi^+$ and
\[
 K_j=(f|_{Z_j})_!\Q_{Z_j}[d],\qquad
 G_j=(f|_{U_j})_!\Q_{U_j}[d].
\]
Localization for $Z_{j-1}\subset Z_j$ gives
\begin{equation}\label{eq:triangle}
 G_j\longrightarrow K_j\longrightarrow K_{j-1}
 \xrightarrow{\delta_j}G_j[1].
\end{equation}
With $j_{\mathcal M}:\mathcal M^+\hookrightarrow\mathcal M$, the
right square in Figure~\ref{fig:fixed-attracting} is Cartesian after
reduction, hence Cartesian on underlying topological spaces.
Proper base change and properness of $\pi^+$ give the equalities
\begin{align}
 (j^+)^*\pi_*\Q_{\mathcal M}[d]
 &\cong\pi^+_*j_{\mathcal M}^*\Q_{\mathcal M}[d]
 =\pi^+_*\Q_{\mathcal M^+}[d],\notag\\
 K_N=f_!\Q_{\mathcal M^+}[d]
 &\cong(p^+)_!\pi^+_*\Q_{\mathcal M^+}[d]
 \cong\cH(\pi_*\Q_{\mathcal M}[d]).\label{eq:proper-base-change}
\end{align}

For a rank-$r$ affine-space bundle $g$, complex orientation identifies
its compactly supported fiber cohomology as
\[
 H_c^k(\C^r,\Q)=
 \begin{cases}\Q(-r),&k=2r,\\0,&k\ne2r,\end{cases}
 \qquad g_!\Q\cong\Q[-2r](-r).
\]
In particular the top-cohomology local system is constant, even when
the transition functions of the affine bundle are not linear.
Equation~\eqref{eq:attracting-factors} therefore gives
\begin{equation}\label{eq:pure-piece}
 G_j\cong\bigoplus_{F:\,A_F\subset U_j}
 (\pi_F)_*\Q_F[d-2r_F^+](-r_F^+).
\end{equation}
We use the convention that a pure complex of weight $d$ has
$\pH^n$ pure of weight $d+n$. A shift $[k]$ raises complex weight by
$k$, and the Tate twist $(-r)$ raises it by $2r$.
Since $F$ is smooth and $\pi_F$ is projective, the terms
\eqref{eq:pure-piece} are pure of complex weight
\[
 (d-2r_F^+)+2r_F^+=d.
\]
This calculation retains the Tate twist; linear transition functions
for the attracting bundles are unnecessary.

Suppose inductively that $K_{j-1}$ is pure of weight $d$. The
connecting morphism in perverse degree $n$ is
\[
 \begin{gathered}
 \delta_j^n:\pH^n(K_{j-1})\longrightarrow\pH^{n+1}(G_j),\\
 \wt\bigl(\pH^n(K_{j-1})\bigr)=d+n,
 \quad\wt\bigl(\pH^{n+1}(G_j)\bigr)=d+n+1.
 \end{gathered}
\]
Strictness of the weight filtration gives
\[
 \Hom_{\mathrm{MHM}}\bigl(\pH^n(K_{j-1}),
                   \pH^{n+1}(G_j)\bigr)=0,
 \qquad \delta_j^n=0 .
\]
Indeed the source and target of the indicated morphism are pure
of weights $d+n$ and $d+n+1$, respectively. The long exact sequence of
\eqref{eq:triangle} consequently reduces to
\begin{equation}\label{eq:perverse-sequence}
 0\longrightarrow\pH^n(G_j)\longrightarrow\pH^n(K_j)
 \longrightarrow\pH^n(K_{j-1})\longrightarrow0.
\end{equation}
Taking weight-graded pieces in \eqref{eq:perverse-sequence} yields
\[
 0=\operatorname{Gr}^W_a\pH^n(G_j)
 \longrightarrow\operatorname{Gr}^W_a\pH^n(K_j)
 \longrightarrow\operatorname{Gr}^W_a\pH^n(K_{j-1})=0
 \quad(a\ne d+n).
\]
Thus $\pH^n(K_j)$ is pure of weight $d+n$ and $K_j$ is pure of
complex weight $d$. By pure-complex decomposition and the
semisimplicity of the underlying pure perverse sheaves
\cite{BBD82,Sai90,Dav24}, realization of \eqref{eq:perverse-sequence}
is split:
\[
 R\pH^n(K_j)\cong R\pH^n(G_j)\oplus R\pH^n(K_{j-1}).
\]
Decomposing the pure complexes into their shifted perverse
cohomology gives
\begin{align}
 R K_j
 &\cong\bigoplus_n R\pH^n(K_j)[-n]\notag\\
 &\cong\bigoplus_n
   \bigl(R\pH^n(G_j)\oplus R\pH^n(K_{j-1})\bigr)[-n]
 \cong R G_j\oplus R K_{j-1}.\label{eq:BB-splitting}
\end{align}
These are actual isomorphisms, not equalities of classes; see
also \cite[Section~5 and Theorem 8]{Bra03}. Using $K_0=0$,
\eqref{eq:proper-base-change}, \eqref{eq:pure-piece} and
\eqref{eq:BB-splitting}, we obtain
\begin{align*}
 \cH(\pi_*\Q_{\mathcal M}[d])
 &\cong R K_N
 \cong\bigoplus_{j=1}^N R G_j\\
 &\cong\bigoplus_F(\pi_F)_*\Q_F[d-2r_F^+]\\
 &=\bigoplus_F(\pi_F)_*\Q_F[\dim F+r_F^- -r_F^+] .
\end{align*}
The last equality uses $d=\dim F+r_F^++r_F^-$.
This proves \eqref{eq:BB}; the splitting is noncanonical, with no
assertion of compatibility with the filtration.
\end{proof}

The direct sum in \eqref{eq:BB} is stronger than an Euler identity.
For example, the positive-weight action on $\C$ gives the mixed
Hodge complex $\Q_{\{0\}}[-1](-1)$ under hyperbolic restriction
of $\Q_\C[1]$. After realization, its split-group contribution is
$t^{-1}$, which becomes $+1$ at $t=1$, whereas its class in the
triangulated Grothendieck group has a negative sign. An Euler
identity alone can therefore lose the multiplicity information
needed for actualness.

\subsection{Shifts and nonnegative intersection-complex multiplicities}

To combine the components belonging to one lifted dimension vector,
we first check that their shifts agree.

\begin{lemma}\label{lem:shift}
For fixed $\widetilde v$ and $\widetilde w$, the numbers $r_F^+$,
$r_F^-$, and $s(\widetilde v)=r_F^--r_F^+$ are independent of the point
and of the connected component of the fixed stable variety.
\end{lemma}
\begin{proof}
At a stable point the graded deformation complex is
$C^0\to C^1\to C^2$, with
\begin{align*}
 C^0={}&\bigoplus_{i,a}\End V_i(a),\\
 C^1={}&\bigoplus_{h,a}\Hom(V_{o(h)}(a),V_{t(h)}(aq^{-1}))\\
       &\quad\oplus\bigoplus_{i,a}
       \bigl(\Hom(W_i(a),V_i(aq^{-1}))
             \oplus\Hom(V_i(a),W_i(aq^{-1}))\bigr),\\
 C^2={}&\bigoplus_{i,a}\Hom(V_i(a),V_i(aq^{-2})).
\end{align*}
The common kernel of the path maps is graded, because each path
has a fixed spectral degree. By Lemma~\ref{lem:cogeneration},
\[
 BS\subset S,\quad \beta S=0
 \ \Longrightarrow\
 S\subset\bigcap_\gamma\ker(\beta B_\gamma)=0 .
\]
Thus graded stability implies ordinary stability. For the ungraded
deformation complex, write $d_0$ for the infinitesimal gauge action
and $d_1=d\mu$ for the moment-map differential. Stability implies
$\ker d_0=0$, and symplectic duality gives
\[
 \operatorname{rank}d_1=\operatorname{rank}d_0
 =\dim\bigoplus_i\End V_i
 =\dim\operatorname{codom}d_1 .
\]
Taking the spectral-character component is exact, yielding for the
graded complex
\[
 H^0=H^2=0,\qquad
 [T_x\mathcal M]=[H^1(C^\bullet)]=[C^1]-[C^0]-[C^2].
\]

Put $v_{i,a,n}=\dim V_i(a,n)$ and $w_{i,a,n}=\dim W_i(a,n)$, and
let $\xi$ record a deck character. After compensating by $g(z)^{-1}$,
a $B_h$ block from degree $n$ to degree $m$ has weight
$m-n-\epsilon(h)$; all other blocks have weight $m-n$. The tangent
character is therefore the explicit Laurent polynomial
\begin{align}
 \Theta_{\widetilde v,\widetilde w}(\xi)
 ={}&\sum_{h,a,n,m}
 v_{o(h),a,n}v_{t(h),aq^{-1},m}\xi^{m-n-\epsilon(h)}\notag\\
 &+\sum_{i,a,n,m}
 \bigl(w_{i,a,n}v_{i,aq^{-1},m}
       +v_{i,a,n}w_{i,aq^{-1},m}\bigr)\xi^{m-n}\notag\\
 &-\sum_{i,a,n,m}
 \bigl(v_{i,a,n}v_{i,a,m}
       +v_{i,a,n}v_{i,aq^{-2},m}\bigr)\xi^{m-n}
 =\sum_{\ell\in\Z}c_\ell\xi^\ell.\label{eq:tangent-character}
\end{align}
At every nonempty stable lift, this is an actual tangent
representation, so $c_\ell\ge0$. Its weight-zero part is tangent to
the fixed locus, and hence
\begin{equation}\label{eq:normal-ranks}
 \dim F=c_0,\qquad
 r_F^+=\sum_{\ell>0}c_\ell,\qquad
 r_F^-=\sum_{\ell<0}c_\ell,\qquad
 d_v=\sum_\ell c_\ell.
\end{equation}
Every coefficient in \eqref{eq:tangent-character} depends only on the
dimension vectors and the fixed deck degrees, not on the point.
This proves constancy across connected components, as well as
\begin{equation}\label{eq:shift}
 s(\widetilde v)=\sum_{\ell<0}c_\ell-\sum_{\ell>0}c_\ell
 =d_v-\dim\M_{J(v)}^\bullet(\Vt,\Wt)-2r_F^+.
\end{equation}
The same dimension calculation verifies the pure-dimension convention
for each graded stable variety.
\end{proof}

Combining Proposition~\ref{prop:stable-fixed} with
Lemmas~\ref{lem:BB} and \ref{lem:shift}, and forgetting Tate twists
while retaining cohomological shifts, gives
\begin{equation}\label{eq:H-standard}
 \cH(\cP_v^{Q_p})
 \cong\bigoplus_{\rho\widetilde v=v}
 \cP_{\widetilde v}^{J(v)}[s(\widetilde v)].
\end{equation}
Every term is regarded as a complex on the common affine base
$\Xt(\Wt)$.

\begin{lemma}\label{lem:positive}
For every $v'\in\mathcal R_{Q_p}(W)$, the complex
$\cH(\cI_{v'}^{Q_p})$ is a finite direct sum of shifts of the allowed
source intersection complexes. Consequently
\begin{equation}\label{eq:h}
 h_{v'}(t)=\sum_{k\in\Z}
 \bigl[\cH(\cI_{v'}^{Q_p}):\Q_{\{0\}}[k]\bigr]t^k
 \in\N[t,t^{-1}]
\end{equation}
is well-defined. Its specialization $h_{v'}=h_{v'}(1)$ is finite and
nonnegative, $h_0=1$, and these quantities do not depend on a sufficiently
large finite source chain.
\end{lemma}
\begin{proof}
By \cite[(3.15) and the preceding discussion]{Nak11}, there
are inclusion and projection maps
\[
 \cI_{v'}^{Q_p}\xrightarrow{\ i\ }\cP_{v'}^{Q_p}
 \xrightarrow{\ r\ }\cI_{v'}^{Q_p},\qquad ri=1 .
\]
Applying the additive functor $\cH$,
\[
 \cH(r)\cH(i)=1,\qquad
 e=\cH(i)\cH(r),\qquad e^2=e.
\]
Thus $\cH(\cI_{v'}^{Q_p})$ is a direct summand of
$K=\cH(\cP_{v'}^{Q_p})$, which by \eqref{eq:H-standard}
and the source decomposition theorem is a finite sum of shifted
source regular-stratum intersection complexes.

To check closure under direct summands, write
$K=\bigoplus_nK_n[-n]$ with semisimple perverse $K_n$. Then
\[
 \Hom\bigl(K_n[-n],K_m[-m]\bigr)
 =\Hom\bigl(K_n,K_m[n-m]\bigr)=0\qquad(n<m).
\]
Let $N\subset\End(K)$ be the ideal of strictly off-diagonal blocks,
which is nilpotent because the index set of nonzero $K_n$ is finite.
For an idempotent $e$ put
$d_0=\bigoplus_n\pH^n(e)[-n]$. Then $d_0^2=d_0$ and $e-d_0\in N$.
The element
\[
 u=e d_0+(1-e)(1-d_0)
 \equiv1\pmod N,\qquad e u=u d_0
\]
is invertible. Consequently $e=ud_0u^{-1}$, and
\begin{equation}\label{eq:retract-decomposition}
 \operatorname{im}(e)\cong
 \bigoplus_n\operatorname{im}\bigl(\pH^n(e)\bigr)[-n].
\end{equation}
Each image is a direct sum of constituents already in $K_n$.
Taking $K=\cH(\cP_{v'}^{Q_p})$ and the idempotent induced by the
summand $\cI_{v'}^{Q_p}$ proves the assertion. It also excludes new
supports and nontrivial local systems; compare \cite[Section~3.5]{Nak11}.

In particular, for finite index sets of nonzero summands,
\[
 \cH(\cI_{v'}^{Q_p})
  \cong\bigoplus_{u,k}(\cI_u^{J_0}[k])^{\oplus b_{u,k}(v')},
 \qquad b_{u,k}(v')\in\mathbb N,
 \qquad h_{v'}(t)=\sum_k b_{0,k}(v')t^k .
\]
Lemma~\ref{lem:common-base} identifies all the source strata under
enlargement of the interval. The functor is defined over their
common affine base, so these multiplicities are unchanged.
Finally the origin is fixed and its attracting contribution is
\[
 \cH(\cI_0^{Q_p})=\cH(\Q_{\{0\}})=\Q_{\{0\}},
 \qquad h_0(t)=1.\qedhere
\]
\end{proof}

\subsection{Comparison at every finite root vector}

\begin{proof}[Proof of Theorems~\ref{thm:main} and \ref{thm:geometric}]
The geometric assertions follow from Lemma~\ref{lem:common-base},
Proposition~\ref{prop:affine-fixed}, \eqref{eq:H-standard} and
Lemma~\ref{lem:positive}. In particular, with the framing fixed, we
have the common base and the multiplicity polynomials
\[
 \Xt(\Wt)\cong (X^T)_{\red},\qquad
 \mathcal R=\mathcal R_{Q_p}(W),\quad
 h_{v'}(t)\in\N[t,t^{-1}]\ (v'\in\mathcal R),\quad h_0(t)=1.
\]
Neither the base nor these polynomials depends on the vector $v$ whose
character coefficient is to be calculated.

Fix an arbitrary finite nonnegative target root vector $v$, and write
$|v|=\sum_{i,a}v_i(a)$. In the set of finite nonnegative root vectors
on $J(v)$, put
\[
 \mathcal L(v)=\{\widetilde v\ge0:\rho\widetilde v=v,\ \M_{J(v)}^\bullet(\Vt,\Wt)\ne\varnothing\},
\]
so $|\widetilde v|=|v|$ for all $\widetilde v\in\mathcal L(v)$.
If a source character coefficient at $\sm\Aroot^{-\widetilde v}$
is nonzero, choose a finite interval $J$ containing the supports of
$\widetilde v,\widetilde w$ and their neighboring vertices. By
Lemma~\ref{lem:Levi} and Proposition~\ref{prop:characters},
\[
 [\sm\Aroot^{-\widetilde v}]\ch L_\infty(\sm)
 =a^J_{\widetilde v,0;\Wt}(1)>0
 \quad\Longrightarrow\quad
 \M_J^\bullet(\Vt,\Wt)\ne\varnothing .
\]
For $\rho\widetilde v=v$, Lemma~\ref{lem:cogeneration} then gives
\[
 \supp_{\mathrm{spatial}}\widetilde v
 \subset [u_--|v|,u_++|v|]\cap\Z\subset J(v)
 \quad\Longrightarrow\quad \widetilde v\in\mathcal L(v).
\]
Here the larger interval $J(v)$ contains the empty boundary neighbors.
Each $\mathcal L(v)$ is finite: its spatial support is bounded and
each nonzero spectral entry lies over the finite support of $v$.
Also $|\mathcal R|<\infty$ by Lemma~\ref{lem:dominant}.
Only the regular labels $v'$ satisfy the dominance condition;
the vector $v$ in this argument is arbitrary.

On the split additive group of source semisimple complexes define the
$\Z[t,t^{-1}]$-linear map
\[
 \varepsilon_0([\cI_{\widetilde u}[k]])
 =\delta_{\widetilde u,0}t^k .
\]
Applying $\cH$ to \eqref{eq:decomp} and using \eqref{eq:H-standard} yields
\[
 \sum_{\widetilde v\in\mathcal L(v)}
 t^{s(\widetilde v)}[\cP_{\widetilde v}^{J(v)}]
 =[\cH(\cP_v^{Q_p})]
 =\sum_{v'\in\mathcal R}
 a^{Q_p}_{v,v';W}(t)[\cH(\cI_{v'}^{Q_p})].
\]
The two evaluations under $\varepsilon_0$ are
\[
 \varepsilon_0([\cP_{\widetilde v}^{J(v)}])
 =a^{J(v)}_{\widetilde v,0;\Wt}(t),\qquad
 \varepsilon_0([\cH(\cI_{v'}^{Q_p})])=h_{v'}(t).
\]
Consequently,
\begin{equation}\label{eq:graded}
 \sum_{\widetilde v\in\mathcal L(v)}
 t^{s(\widetilde v)}a^{J(v)}_{\widetilde v,0;\Wt}(t)
 =\sum_{v'\in\mathcal R}
 a^{Q_p}_{v,v';W}(t)h_{v'}(t).
\end{equation}
Both sums are finite by the preceding bounds.

Set $t=1$ and write $h_{v'}=h_{v'}(1)$.
Lemma~\ref{lem:Levi}, Proposition~\ref{prop:characters} and
\eqref{eq:fold} give, for every $v$,
\begin{align}
 [\topm\Aroot^{-v}]\ph(\ch L_\infty(\sm))
 &=\sum_{\widetilde v\in\mathcal L(v)}
    [\sm\Aroot^{-\widetilde v}]\ch L_\infty(\sm)\notag\\
 &=\sum_{\widetilde v\in\mathcal L(v)}
    a^{J(v)}_{\widetilde v,0;\Wt}(1)\notag\\
 &=\sum_{v'\in\mathcal R} h_{v'}a^{Q_p}_{v,v';W}(1)\notag\\
 &=\sum_{v'\in\mathcal R}h_{v'}[\topm\Aroot^{-v}]
       \ch L_p(\topm\Aroot^{-v'}).
 \label{eq:coefficient-identification}
\end{align}
The third equality is precisely \eqref{eq:graded} at $t=1$.
Each regular label $v'\in\mathcal R$ has
\[
 w-C_qv'\ge0,\qquad
 \wt(\topm\Aroot^{-v'})=\lambda-\sum_{i,a}v'_i(a)\alpha_i,
 \qquad h_{v'}\in\N .
\]
These are dominant complete highest monomials of integrable simples.
Since $\mathcal R$ is finite, the rightmost expression in
\eqref{eq:coefficient-identification} is the coefficient of the
character of the actual module
\begin{equation}\label{eq:actual}
 \mathcal V_{\sm,p}
 =\bigoplus_{v'\in\mathcal R}
 L_p\!\left(\topm\Aroot^{-v'}\right)^{\oplus h_{v'}}.
\end{equation}

It remains to ensure that the compared monomials exhaust both
characters, including the full ordinary weights. Define the highest-root
cones
\[
 \Gamma_\infty(\sm)
 =\{\sm\Aroot^{-\widetilde u}:\widetilde u\ge0\},\qquad
 \Gamma_p(\topm)
 =\{\topm\Aroot^{-u}:u\ge0\},
\]
where all root vectors are finitely supported. By the root-cone
property of highest characters and \eqref{eq:fold},
\[
 \supp\bigl(\ph(\ch L_\infty(\sm))\bigr)
 \subset \ph(\Gamma_\infty(\sm))\subset\Gamma_p(\topm).
\]
For the target, the same property gives
\[
 \supp\ch\mathcal V_{\sm,p}\subset
 \bigcup_{v'\in\mathcal R}
 \{\topm\Aroot^{-(v'+u)}:u\ge0\}
 \subset\Gamma_p(\topm).
\]
For $u=v-v'\ge0$, the complete monomial in the summand with highest
monomial $\topm\Aroot^{-v'}$ satisfies
\[
 (\topm\Aroot^{-v'})\Aroot^{-u}=\topm\Aroot^{-v},
 \qquad
 \left(\lambda-\sum_{i,a}v'_i(a)\alpha_i\right)
 -\sum_{i,a}u_i(a)\alpha_i=\lambda-\sum_{i,a}v_i(a)\alpha_i .
\]
Furthermore, Lemma~\ref{lem:root-independent} implies
\[
 \topm\Aroot^{-v}=\topm\Aroot^{-u}
 \ \Longrightarrow\ C_q(v-u)=0\ \Longrightarrow\ v=u.
\]
We can therefore sum the equalities
\eqref{eq:coefficient-identification} over the highest-root cone in
the completed character ring. This gives
\[
 \ph(\ch L_\infty(\sm))=\ch\mathcal V_{\sm,p}
 =\sum_{v'\in\mathcal R}h_{v'}\ch L_p(\topm\Aroot^{-v'}).
\]
By Lemma~\ref{lem:root-independent}, $\topm\Aroot^{-v'}=\topm$
only for $v'=0$; hence the multiplicity of $L_p(\topm)$ is
$h_0=h_0(1)=1$. This proves both theorems.
\end{proof}

The order of choices in the proof is essential: $\Xt(\Wt)$ and
$h_{v'}(t)$ are fixed before choosing $J(v)$. No single finite Levi
is required to contain the whole source character.
The full highest weights in \eqref{eq:actual} are prescribed
relative to $\lambda$. If $\lambda$ is changed by an allowed weight
$\eta$ annihilated by every simple coroot, all characters on both sides
are multiplied by the same one-dimensional character
$e^\eta$, and their multiplicities are unchanged. The shifts in
\eqref{eq:graded} disappear at $t=1$; we do not assert an unshifted
$(q,t)$-character identity. Nor does $h_0=1$ force all the other
multiplicities to vanish.

\subsection{A finite test for the simple constituents}

The geometric multiplicities can also be recovered from finitely many
ordinary character coefficients. For an integral dimension vector $v$,
write $|v|=\sum_{i,a}v_i(a)$ and let
$b_v=[\topm\Aroot^{-v}]\Phi_p(\ch L_\infty(\sm))$.

\begin{corollary}\label{cor:finite-test}
For $v\in\mathcal R_{Q_p}(W)$ the multiplicities in
Theorem~\ref{thm:main} are uniquely determined by
\begin{equation}\label{eq:recursive-h}
 h_v=b_v-
 \sum_{\substack{u\in\mathcal R_{Q_p}(W)\\u\le v,\ u\ne v}}
 a^{Q_p}_{v,u;W}(1)h_u ,
 \qquad h_0=1 ,
\end{equation}
where $u\le v$ means entrywise inequality. In particular, the folded
character is simple precisely when $h_v=0$ for every nonzero regular
label $v$.
If the framing levels in each $q^{\mathbb Z}$-coset lie in an
interval of length at most one, then
\[
 \Phi_p(\ch L_\infty(\sm))=\ch L_p(\topm).
\]
\end{corollary}
\begin{proof}
Choose any ordering of the finite set $\mathcal R_{Q_p}(W)$ that
refines increasing $|v|$. By Proposition~\ref{prop:characters},
\[
 a^{Q_p}_{v,u;W}(1)=0\ (u\not\le v),
 \qquad a^{Q_p}_{v,v;W}(1)=1 .
\]
The second equality is the multiplicity-one highest term. Equation
\eqref{eq:coefficient-identification} now reads
\[
 b_v=h_v+
 \sum_{\substack{u\in\mathcal R_{Q_p}(W)\\u\le v,\ u\ne v}}
 a^{Q_p}_{v,u;W}(1)h_u .
\]
The matrix on the right is unitriangular in the chosen order, proving
\eqref{eq:recursive-h}; the positivity of its solution comes from
Lemma~\ref{lem:positive}, not from unitriangularity alone.
Indeed, the coefficient matrix of the simple characters at the
regular highest monomials is
\[
 M=(a^{Q_p}_{v,u;W}(1))_{v,u\in\mathcal R_{Q_p}(W)},
 \qquad \det M=1 .
\]
In vector notation the recursion is
\[
 \boldsymbol b=M\boldsymbol h,\qquad
 \boldsymbol h=M^{-1}\boldsymbol b.
\]
The invertible matrix proves linear independence on these
coefficients. Let $e_0$ denote the coordinate vector of the
origin label. Since $h_0=1$, the equality
\[
 \Phi_p(\ch L_\infty(\sm))=\ch L_p(\topm)
 \quad\Longleftrightarrow\quad
 \boldsymbol b=Me_0
 \quad\Longleftrightarrow\quad
 \boldsymbol h=e_0
\]
is precisely the claimed simplicity criterion.
For the last assertion let $[a_c,b_c]$ be the interval of framing
levels in coset $c$. Then
\[
 b_c-a_c\le1\quad\Longrightarrow\quad
 [a_c+1,b_c-1]\cap\mathbb Z=\varnothing .
\]
Lemma~\ref{lem:dominant} forces every regular vector to be zero, so
$\mathcal R_{Q_p}(W)=\{0\}$. Applying Theorem~\ref{thm:main}
with $h_0=1$ gives the equality.
\end{proof}

The recursion involves only the finite set $\mathcal R_{Q_p}(W)$.
It reduces the problem of finding the constituent multiplicities to
a unitriangular linear system; computing the regular labels and their
transition coefficients remains necessary.

For example, the short-spectral-width assertion applies to
$m_Y=Y_{0,a}Y_{p,a}$, even though the two lifted factors coincide
after folding:
\[
 \Phi_p\bigl(\chi_q L_\infty(Y_{0,a}Y_{p,a})\bigr)
 =\chi_q L_p(Y_{\bar0,a}^{2}),
\]
with the compatible ordinary weights fixed in the introduction.
This example satisfies the hypotheses of the corollary without a
spectral-separation assumption on the lifted vertices.

\subsection*{Funding.}
The National Natural Science Foundation of China (grant 12271085) and the Natural Science Foundation of Heilongjiang Province (grant PL2024A007) supported this work in part.

\subsection*{Data availability statement.}
No external datasets were used.

\subsection*{Conflict of interest.}
The authors declare no competing interests.

\subsection*{Use of AI tools.}
The authors used ChatGPT (version GPT 6.3 Astra, OpenAI) solely for language polishing and for checking that the conclusions stated in the paper are consistent with the results proved. The tool did not contribute to the formulation of the problems, to the mathematics, or to the results. The authors directed all use of the tool, reviewed and verified all of its output, and take full responsibility for the content of the manuscript.

\end{document}